\documentclass[a4paper,11pt,reqno]{amsart}

\usepackage[T1]{fontenc}
\usepackage{lmodern}
\usepackage{amsmath,amssymb,amsthm,mathtools,mathrsfs,esint}
\usepackage{geometry,microtype,xcolor,hyperref,cleveref,needspace}

\allowdisplaybreaks

\definecolor{LinkBlue}{rgb}{0.08,0.16,0.52}
\definecolor{CiteRed}{rgb}{0.55,0.08,0.08}
\hypersetup{
  colorlinks=true,
  linkcolor=LinkBlue,
  citecolor=CiteRed,
  urlcolor=LinkBlue,
  pdftitle={A Curvature Gap for Embedded Minimal Hypersurfaces in Spheres},
  pdfauthor={Fagui Li and Yuhang Zhao}
}

\numberwithin{equation}{section}

\newtheorem{theorem}{Theorem}[section]
\newtheorem{proposition}[theorem]{Proposition}
\newtheorem{lemma}[theorem]{Lemma}
\newtheorem{corollary}[theorem]{Corollary}
\newtheorem{remark}[theorem]{Remark}

\newcommand{\R}{\mathbb R}
\newcommand{\Sph}{\mathbb S}
\newcommand{\Vol}{\operatorname{Vol}}
\newcommand{\Ric}{\operatorname{Ric}}
\newcommand{\diam}{\operatorname{diam}}
\newcommand{\spec}{\operatorname{spec}}
\newcommand{\dist}{\operatorname{dist}}
\newcommand{\tr}{\operatorname{tr}}
\newcommand{\dd}{\,d}
\newcommand{\norm}[1]{\left\lVert #1\right\rVert}

\title{A Curvature Gap for Embedded Minimal Hypersurfaces in Spheres}

\author[F. Li]{Fagui Li}
\address{Frontier Interdisciplinary Domain, Beijing Institute of Technology, Zhuhai, Guangdong 519088, P. R. China}
\email{lifagui@bitzh.edu.cn}

\author[Y. Zhao]{Yuhang Zhao${}^{*}$}
\address{School of Mathematics and Statistics, Hainan University, Haikou, China}
\email{yuhangzhao@hainanu.edu.cn}

\thanks{${}^{*}$Corresponding author.}
\thanks{Fagui Li is partially supported by NSFC (No. 12271040 and 12501061), the Guangdong Provincial Association for Science and Technology Youth Talent Support Program (No. SKXRC2026424), and the Research Start-up Funding of Beijing Institute of Technology (No. 5640011253301).  Yuhang Zhao is supported by a start-up grant from Hainan University (No. XJ2600004145)}
\begin{document}

\begin{abstract}
Let $M^n\subset\Sph^{n+1}(1)$ be a smooth closed connected embedded
minimal hypersurface, $n\ge3$, and let $S=|A|^2$ denote the squared
norm of its second fundamental form. We prove that, unless $M$ is
totally geodesic or congruent to a Clifford minimal hypersurface,
\[
 \max_M S>n+2^{-40}n^{-8}.
\]
In particular, no constancy assumption on $S$ (equivalently, on the
scalar curvature) and no pointwise lower bound $S_{\min}\ge n$ are
required. The proof combines integral curvature identities and first eigenvalue estimates with quantitative estimates for the principal curvatures, a global radial parametrization over a Clifford hypersurface, and local Jacobi rigidity.
\end{abstract}
\maketitle

\section{Introduction}

Let $M^n\subset\Sph^{n+1}(1)$ be a smooth closed connected minimal
hypersurface and let $S=|A|^2$ denote the squared norm of its second
fundamental form. We write $S_{\max}=\max_M S$ and $S_{\min}=\min_M S$.  Simons' identity \cite{Simons1968} gives
\[
\frac12\Delta S=|\nabla A|^2+S(n-S).
\]
Consequently, if $S\le n$ everywhere, then $S\equiv0$ or $S\equiv n$.  The equality classification of Chern--do Carmo--Kobayashi \cite{ChernDoCarmoKobayashi1970} and Lawson \cite{Lawson1969} identifies the second case with a Clifford minimal hypersurface
\[
\mathcal C_{p,q}
 =\Sph^p\!\left(\sqrt{\frac pn}\right)
  \times\Sph^q\!\left(\sqrt{\frac qn}\right),
 \qquad p,q\ge1,\quad p+q=n,
\]
up to an ambient isometry.

For minimal submanifolds of higher codimension, related rigidity theorems were proved by
Li--Li \cite{LiLi1992} and Chen--Xu \cite{ChenXu1993}. Peng--Terng \cite{PengTerng1983,PengTerng1983b} initiated the
second-gap program and developed identities that remain fundamental in the study of
Chern's conjecture. Chang \cite{Chang1993} proved the
isoparametricity of closed minimal hypersurfaces with constant scalar curvature in
$\Sph^4$. For the pointwise pinching problem with $n\le S\le n+\varepsilon$,
without assuming that $S$ is constant, Cheng--Ishikawa \cite{ChengIshikawa1999} obtained an early
refinement, Ding--Xin \cite{DingXin2011} obtained a quantitative gap, and
Xu--Xu \cite{XuXu2014,XuXu2017} and Lei--Xu--Xu \cite{LeiXuXu2017}
subsequently sharpened the pinching estimates. In the
constant-scalar-curvature setting, Yang--Cheng \cite{YangCheng1998} and
Suh--Yang \cite{SuhYang2007} obtained further second-gap improvements. For surveys and the
relation with isoparametric hypersurfaces, see Ge--Tang \cite{GeTang2012}
and Cheng--Wei \cite{ChengWei2025}.

Other rigidity results concern dimension four or impose additional trace conditions.
Deng--Gu--Wei \cite{DengGuWei2017} proved an isoparametric rigidity theorem
for closed Willmore minimal hypersurfaces with constant scalar curvature in
$\Sph^5$. Li \cite{Li2022} treated the four-dimensional Chern problem
under additional curvature assumptions; Ge--Li \cite{GeLi2025} introduced the
Integral--Einstein framework for constant scalar curvature hypersurfaces;
and Tang--Wei--Yan \cite{TangWeiYan2020} and Tang--Yan \cite{TangYan2023}
obtained isoparametricity criteria based on trace and principal-curvature data. For closed minimal hypersurfaces with constant scalar curvature in
$\Sph^5$, Ge--Liu--Luo--Yan \cite{GeLiuLuoYan2026} proved isoparametricity under
constant Gauss--Kronecker curvature, and He--Xu--Zhao \cite{HeXuZhao2026}
obtained the classification under constant third mean curvature.
For constant scalar curvature and constant cubic trace,
Cheng--Wei--Yamashiro \cite{ChengWeiYamashiro2021},
Ge--Tan--Yan--Zhang \cite{GeTanYanZhang2026}, and Guan \cite{Guan2026}
obtained further second-gap and rigidity results.
In the embedded category, Tan--Tang--Xie--Yan \cite{TanTangXieYan2026} proved local finiteness of
the possible constant values of $S$ under the additional assumption that
$\tr(A^3)$ is constant.
Ge--Tan--Yan--Zhang \cite{GeTanYanZhang2025} also studied the minimal
Willmore setting.

Firester--Tsiamis \cite{FiresterTsiamis2026} disproved the higher-codimensional
Chern--do Carmo--Kobayashi discreteness conjecture in a range of dimensions
and codimensions; these counterexamples
do not concern the hypersurface case considered here. In higher
codimension, Ge--Li--Zhang \cite{GeLiZhang2026} established an explicit second-gap theorem
under the flat-normal-bundle assumption, while Lei \cite{Lei2026} and
Xu--Zhao \cite{XuZhao2026} obtained recent rigidity and pinching results
for general higher codimension.

Cui and Wang \cite[Corollary~1.2]{CuiWang2026} deduced from a gap
for the first Jacobi eigenvalue that, for each $n\ge2$, there exists
$c(n)>0$ such that every closed embedded minimal hypersurface in
$\Sph^{n+1}(1)$ with $S_{\max}\le n+c(n)$ is either an equator or
a Clifford hypersurface. For $n\ge3$, the constant $c(n)$ in their proof
is implicit. We give an explicit value of $c(n)$ by a different argument.
\begin{theorem}\label{thm:main-intro}
Let $n\ge3$. If $M^n\subset\Sph^{n+1}(1)$ is a smooth closed connected
embedded minimal hypersurface which is neither totally geodesic nor
congruent to a Clifford minimal hypersurface, then
\begin{equation}\label{eq:main-intro}
 S_{\max}>n+2^{-40}n^{-8}.
\end{equation}
\end{theorem}
\begin{remark}\label{rem:embeddedness}
The embeddedness assumption in Theorem~\ref{thm:main-intro} cannot be
removed. Indeed, Otsuki's families of closed rotational minimal
immersions contain non-isoparametric examples approaching the minimal
Clifford hypersurface, with their principal curvatures converging
uniformly to the corresponding Clifford values; see
Otsuki \cite{Otsuki1970} and Perdomo \cite[Lemma~4.4]{Perdomo2010}. In particular, for every $n\ge3$
there exist closed, nonembedded, non-Clifford minimal immersions
$M_k^n\looparrowright\Sph^{n+1}(1)$ such that
\[
 S_{\max}(M_k)>n,\qquad S_{\max}(M_k)\longrightarrow n.
\]
Thus no positive dimension-dependent curvature gap of the form in
Theorem~\ref{thm:main-intro} can hold for arbitrary immersed minimal
hypersurfaces.
\end{remark}

\begin{remark}\label{rem:uniform-gap}
In our preprint \cite{LiZhaoUniform2026},
we use a different argument to strengthen the conclusion of
Theorem~\ref{thm:main-intro} to
\[
  S_{\max}>n+10^{-6}.
\]
The argument combines a logarithmic Sobolev inequality with the
Peng--Terng identities to control the moments of $S-n$. We then
transfer a cutoff of $S-n$ to a Clifford hypersurface and estimate
its projection onto the spherical harmonics of total degree at most
two. On the orthogonal complement, the spectrum of $-\Delta$ lies
in $[3n,\infty)$, giving a uniform spectral gap after normalization
by $n$.
\end{remark}


The proof proceeds as follows. Assume that
$S_{\max}\le n+\delta$ for a sufficiently small $\delta>0$. The Simons and
Peng--Terng identities, together with the embedded normal-tube estimate
of Duncan--Sire--Spruck \cite[Proposition~2.1]{DuncanSireSpruck2024}
(see also Zhao \cite[Proposition~2.2]{Zhao2026Eigenvalue}) and the
Choi--Wang \cite{ChoiWang1983} eigenvalue estimate, give quantitative control of the
curvature and its first derivatives. A weighted point-selection argument, adapted from Li--Zhao
\cite{LiZhaoGap2026}, then produces a point where the principal curvatures are
close to a Clifford spectrum. A diameter estimate and parallel transport
propagate this information globally, yielding a fixed ambient splitting and a
one-sheeted radial identification of $M$ with a Clifford hypersurface.
Finally, a quadratic ambient defect and the Clifford Jacobi spectrum give
quantitative local rigidity. We balance the ambient projection in graph
coordinates and retain the separate weights of the two normal-tilt components.
This yields rigidity for projection errors at most $2^{-10}n^{-3/2}$.
Combining this result with the preceding geometric estimates gives the
explicit curvature gap in the main theorem.
Embeddedness is used in the volume estimate, the Choi--Wang eigenvalue
bound, and the one-sheetedness of the radial projection.

Sections~\ref{sec:preliminaries} and~\ref{sec:analytic} establish the
geometric and analytic estimates. Sections~\ref{sec:clustering}
and~\ref{sec:graph} prove spectral clustering and construct the radial
identification. Section~\ref{sec:rigidity} proves local rigidity, and
Section~\ref{sec:main-proof} completes the proof of
Theorem~\ref{thm:main-intro}.

\section{Preliminaries}\label{sec:preliminaries}

Throughout, unless a statement explicitly says otherwise,
$M^n\subset\Sph^{n+1}(1)$ is a smooth closed connected embedded minimal
hypersurface and $n\ge3$. Let $g_M$ be the induced metric and $\nabla$
its Levi--Civita connection. Distances and diameters on Riemannian
manifolds are intrinsic. Let $X:M\to\Sph^{n+1}(1)\subset\R^{n+2}$ be the inclusion. By the
Jordan--Brouwer separation theorem, $M$ is two-sided; we fix a global unit
normal $\nu$, with $D_Z\nu=-AZ$, where $D$ is the Euclidean connection.
We use the convention $\Delta=\tr_{g_M}\nabla^2$. In a local
orthonormal frame, $h=(h_{ij})$ denotes the second fundamental form and
$A=(h_i{}^j)$ the shape operator, with $h(Y,Z)=g_M(AY,Z)$.
We denote the principal curvatures by $\kappa_1,\dots,\kappa_n$. We write $d\mu$ for the induced volume measure.
Covariant derivatives are denoted by
$h_{ijk}=h_{ij;k}=(\nabla_{e_k}h)_{ij}$ and $h_{ij;kl}$, with the
rightmost derivative index applied last. The Codazzi equation makes
$h_{ijk}$ symmetric in all three indices.
Tensor norms in curvature identities are Hilbert--Schmidt norms.
For a linear map $T:V\to W$ between finite-dimensional inner-product
spaces, its operator norm and Hilbert--Schmidt norm are
\[
 \|T\|_{\mathrm{op}}
 :=\sup_{z\ne0}\frac{|Tz|_W}{|z|_V}
 =\sup_{|z|_V=1}|Tz|_W,\qquad
 |T|_{\mathrm{HS}}^2:=\sum_i|Te_i|_W^2,
\]
where $(e_i)$ is any orthonormal basis of $V$. In particular,
$\|T\|_{\mathrm{op}}\le|T|_{\mathrm{HS}}$.
Differences of ambient orthogonal projections are measured in the Euclidean
operator norm unless stated otherwise. For metric comparisons,
we use the uniform operator norms induced by the reference metric;
our conventions for covariant and contravariant two-tensors are made
explicit in Corollary~\ref{cor:radial-metric}.
For a smooth map $G:(N,g_N)\to(P,g_P)$, an unevaluated differential
norm means the uniform bound
\[
 \|dG\|_{\mathrm{op}}:=\sup_{x\in N}\|dG_x\|_{\mathrm{op}},
\]
where each pointwise operator norm is taken with respect to the given
source and target metrics. Minimality and the definition
of $S$ give
\[
\sum_{i=1}^n\kappa_i=0,
 \qquad
 S=|A|^2=\sum_{i=1}^n\kappa_i^2.
\]

\subsection{Elementary curvature identities}

\begin{lemma}
At every point of $M$,
\begin{equation}\label{eq:eigenvalue-bound}
 \kappa_i^2\le\frac{n-1}{n}S
 \qquad(1\le i\le n),
\end{equation}
and hence
\[
\Ric_M\ge(n-1)\left(1-\frac Sn\right)g_M.
\]
In particular, if $S\le n+x$, then
\begin{equation}\label{eq:ricci-lower-x}
 \Ric_M\ge-(n-1)\frac xn g_M.
\end{equation}
\end{lemma}

\begin{proof}
Since $\kappa_i=-\sum_{j\ne i}\kappa_j$, Cauchy's inequality gives
\[
 \kappa_i^2\le(n-1)\sum_{j\ne i}\kappa_j^2
 =(n-1)(S-\kappa_i^2),
\]
which is \eqref{eq:eigenvalue-bound}.  In a principal frame, the Gauss equation gives
\[
 \Ric(e_i,e_i)=(n-1)-\kappa_i^2.
\]
The other assertions follow immediately.
\end{proof}

\begin{lemma}[Simons' formula \cite{Simons1968}]
One has
\[
\frac12\Delta S=|\nabla A|^2+S(n-S)
\]
and
\begin{equation}\label{eq:simons-integrated}
 \int_M|\nabla A|^2\dd\mu
 =\int_M S(S-n)\dd\mu.
\end{equation}
If $S_{\max}\le n$, then $S\equiv0$ or $S\equiv n$.
\end{lemma}


\subsection{Normal-tube volume bound}

Write $V_{n+1}:=\Vol(\Sph^{n+1}(1))$.

\begin{proposition}
If $S\le n+1$, then
\begin{equation}\label{eq:V0-bound}
 \Vol(M)\le V_n^0,
 \qquad V_n^0:=4\sqrt{n+1}\,V_{n+1}.
\end{equation}
\end{proposition}

\begin{proof}
Let $\kappa_{\max}=\max_{x,i}|\kappa_i(x)|$ and set
$t_0=1/(4\sqrt{n+1})$. The normal map $(x,t)\mapsto\cos t\,X(x)+\sin t\,\nu(x)$ has Jacobian
\[
 \mathcal J(x,t)=(\cos t)^n\prod_{i=1}^n(1-\kappa_i(x)\tan t).
\]
Since $\kappa_{\max}\le\sqrt{n+1}$ and
$\kappa_{\max}\tan t_0\le2\sqrt{n+1}\,t_0=1/2$, this interval lies strictly
inside the focal range. Apply Proposition~2.1 of Duncan--Sire--Spruck
\cite{DuncanSireSpruck2024} with each of the normals $\nu$ and $-\nu$.
Minimality makes its mean-convexity hypothesis valid on both sides.
The two one-sided normal tubes remain embedded up to the focal time;
being contained in the two opposite complementary components of $M$,
they are disjoint. Their Proposition~2.2, equations (2.14)--(2.15),
therefore gives
\begin{equation}\label{eq:two-sided-tube-volume}
 V_{n+1}\ge
 \int_M\int_{-t_0}^{t_0}\mathcal J(x,t)\,dt\,d\mu(x).
\end{equation}

For $|u|\le1/2$, one has $\log(1-u)\ge-u-u^2$.
Indeed, the derivative of $\log(1-u)+u+u^2$ is
$u(1-2u)/(1-u)$, so this function has minimum zero at $u=0$ on that
interval. Since $|t|\le t_0\le1/8$, we also have
$|\tan t|\le2|t|$ and $\log\cos t\ge-t^2$. It follows that
\begin{align*}
 \log \mathcal J(x,t)
 &\ge-nt^2-\tan t\sum_i\kappa_i
               -\tan^2t\sum_i\kappa_i^2\\
 &\ge-nt^2-4(n+1)t^2\ge-\frac5{16}.
\end{align*}
Here the linear term vanishes because $\sum_i\kappa_i=0$.
Thus $\mathcal J(x,t)\ge e^{-5/16}>1/2$ on the entire tube. Substitution into
\eqref{eq:two-sided-tube-volume} gives
$V_{n+1}\ge t_0\Vol(M)$, which proves \eqref{eq:V0-bound}.
\end{proof}
\subsection{Eigenvalue comparison and a polynomial diameter bound}

Let $\lambda_1(M)$ denote the first positive eigenvalue of $-\Delta$.
The following eigenvalue estimate is due to Choi--Wang \cite{ChoiWang1983}.

\begin{proposition}\label{prop:choi-wang}
If $M^n\subset\Sph^{n+1}(1)$ is closed, embedded, and minimal, then
\[
\lambda_1(M)\ge\frac n2.
\]
\end{proposition}

Yau's first-eigenvalue conjecture \cite{Yau1982} asserts that
$\lambda_1(M)=n$ for every closed embedded minimal hypersurface
$M^n\subset\Sph^{n+1}(1)$. Results supporting this conjecture include the
work of Choe--Soret \cite{ChoeSoret2009} on symmetric minimal surfaces in
$\Sph^3$, the results of Tang--Yan \cite{TangYan2013} and
Tang--Xie--Yan \cite{TangXieYan2014} for isoparametric hypersurfaces and
related first-eigenvalue results for their focal submanifolds, and
quantitative improvements over the Choi--Wang lower bound due to
Duncan--Sire--Spruck \cite{DuncanSireSpruck2024},
Jim\'enez--Tapia Chinchay--Zhou \cite{JimenezTapiaZhou2026}, and
Zhao \cite{Zhao2023Eigenvalue, Zhao2026Eigenvalue}.

\begin{lemma}\label{lem:two-ball-cheng}
Let $(N^n,g)$ be closed and connected, let $d=\diam(N)$, and suppose
$\Ric_N\ge-(n-1)Kg$ for some $K\ge0$.  Then
\begin{equation}\label{eq:two-ball-cheng}
 \lambda_1(N)\le2(n-1)^2K+\frac{4n(n+4)}{d^2}.
\end{equation}
\end{lemma}

\begin{proof}
Choose $p,q\in N$ with $\dist(p,q)=d$. For $0<R<d/2$, the geodesic balls
$B(p,R)$ and $B(q,R)$ are disjoint.  Extending Dirichlet test functions
by zero and taking a linear combination with mean zero shows that
$\lambda_1(N)$ is at most the larger of the first Dirichlet eigenvalues
of these two balls.  Cheng comparison \cite{Cheng1975} bounds each of
them by the first Dirichlet eigenvalue of the radius-$R$ ball in the
space form of curvature $-K$.

Let $\phi$
be the positive radial first eigenfunction of the Euclidean radius-$R$ ball,
with eigenvalue $\mu$; thus $\phi'\le0$.  Put
\[
 w_K(r)=
 \left(\frac{\sinh(\sqrt K r)}{\sqrt K}\right)^{n-1},
\]
with the usual limiting interpretation when $K=0$.  If
$I_0=\int_0^R\phi^2w_K\,dr$ and
$I_1=\int_0^R(\phi')^2w_K\,dr$, the Euclidean radial equation and
integration by parts give
\[
 I_1=\mu I_0-(n-1)\int_0^R\phi\phi'
 \left(\sqrt K\coth(\sqrt K r)-\frac1r\right)w_K\,dr.
\]
The elementary bound
$0\le\sqrt K\coth(\sqrt K r)-r^{-1}\le\sqrt K$ and
Cauchy's inequality imply
\[
 I_1\le\mu I_0+(n-1)\sqrt K\sqrt{I_0I_1}.
\]
Consequently the hyperbolic Rayleigh quotient of $\phi$ is at most
$((n-1)\sqrt K+\sqrt\mu)^2$, hence at most
$2(n-1)^2K+2\mu$.  Finally, the Euclidean radial test function
$R^2-r^2$ gives
\[
 \mu\le\frac{n(n+4)}{2R^2}.
\]
Letting $R\uparrow d/2$ proves \eqref{eq:two-ball-cheng}.
\end{proof}

\begin{corollary}\label{cor:polynomial-diameter}
If $M$ is embedded and
\[
S_{\max}\le n+\delta,
 \qquad0<\delta\le\frac18,
\]
then
\begin{equation}\label{eq:diameter-polynomial}
 \diam(M)\le4\sqrt{n+4}.
\end{equation}
\end{corollary}

\begin{proof}
By \eqref{eq:ricci-lower-x}, one may take $K=\delta/n$ in
Lemma~\ref{lem:two-ball-cheng}.  Proposition~\ref{prop:choi-wang}
therefore gives, with $d=\diam(M)$,
\[
 \frac n2\le\frac{2(n-1)^2}{n}\delta
 +\frac{4n(n+4)}{d^2}
 \le\frac n4+\frac{4n(n+4)}{d^2}.
\]
Rearrangement proves \eqref{eq:diameter-polynomial}.
\end{proof}

\section{Analytic estimates and a spherical mean-value inequality}\label{sec:analytic}

\subsection{The Bochner inequality}

Set
\[
 \Gamma_n:=\frac{n+3+\sqrt{17n^2-26n+9}}{2n},
 \qquad
 a_n^\nabla:=(5+\Gamma_n)n+4+\Gamma_n,
\]
\[
 L_n^{\mathrm{sel}}:=(5+\Gamma_n)(n+1)=a_n^\nabla+1.
\]
Notice that $\Gamma_n<3$ for every $n\ge3$. Indeed,
\[
 (5n-3)^2-(17n^2-26n+9)=4n(2n-1)>0,
\]
so $\sqrt{17n^2-26n+9}<5n-3$ and hence $\Gamma_n<3$.

\begin{lemma}
If $S\le n+1$, then
\begin{equation}\label{eq:w-subsolution}
 \frac12\Delta |\nabla A|^2\ge|\nabla^2A|^2-a_n^\nabla|\nabla A|^2.
\end{equation}
In particular,
\begin{equation}\label{eq:hessA-L2-sharp}
 \int_M|\nabla^2A|^2\,d\mu
 \le a_n^\nabla\int_M|\nabla A|^2\,d\mu.
\end{equation}
\end{lemma}

\begin{proof}
The Peng--Terng formula \cite{PengTerng1983} states that
\begin{equation}\label{eq:peng-terng}
 \frac12\Delta |\nabla A|^2
 =|\nabla^2A|^2+(2n+3-S)|\nabla A|^2
  -\frac32|\nabla S|^2-3(\mathcal A-2\mathcal B),
\end{equation}
where, in a principal frame,
\[
 \mathcal A=\sum_{i,j,k}\kappa_i^2h_{ijk}^2,
 \qquad \mathcal B=\sum_{i,j,k}\kappa_i\kappa_jh_{ijk}^2.
\]
The dimension-dependent Peng--Terng estimate of Ge--Li--Zhang
\cite[Lemma~3.4]{GeLiZhang2026}, specialized to codimension one, gives
\begin{equation}\label{eq:Gamma-PT}
 3(\mathcal A-2\mathcal B)\le\Gamma_nS|\nabla A|^2.
\end{equation}
Together with $|\nabla S|^2\le4S|\nabla A|^2$, this yields
\[
 \frac12\Delta |\nabla A|^2
 \ge|\nabla^2A|^2+\bigl(2n+3-(7+\Gamma_n)S\bigr)|\nabla A|^2.
\]
Since $S\le n+1$,
\[
 2n+3-(7+\Gamma_n)S\ge-a_n^\nabla.
\]
This proves \eqref{eq:w-subsolution}; integration proves
\eqref{eq:hessA-L2-sharp}.
\end{proof}

\subsection{The combined curvature energy}

\begin{lemma}
\label{lem:scalar-energy}
Suppose $M$ is not totally geodesic and
$S\le n+\delta$, where $0<\delta\le n/64$. Then
\begin{equation}\label{eq:scalar-energy}
 \int_M(S-n)^2\,d\mu\le10\int_M|\nabla A|^2\,d\mu.
\end{equation}
\end{lemma}
\begin{proof}
Integrated Simons' identity gives
\[
 \int_M|\nabla A|^2\,d\mu
 =\int_M S^2\,d\mu-n\int_M S\,d\mu
 \le\delta\int_M S\,d\mu.
\]
By $\lambda_1(M)\ge n/2$, the Poincar\'e inequality, and
$|\nabla S|^2\le4S|\nabla A|^2$, we have
\begin{align*}
 \int_M S^2\,d\mu
 -\frac{1}{\Vol(M)}\left(\int_M S\,d\mu\right)^2
 &\le\frac2n\int_M|\nabla S|^2\,d\mu
 \le8\left(1+\frac\delta n\right)
       \int_M|\nabla A|^2\,d\mu.
\end{align*}
Subtracting the first identity from this estimate yields
\begin{align*}
 \frac{\int_M S\,d\mu}{\Vol(M)}
 \left(n\Vol(M)-\int_M S\,d\mu\right)
 &\le\left(7+\frac{8\delta}{n}\right)
       \int_M|\nabla A|^2\,d\mu
       \le\delta\left(7+\frac{8\delta}{n}\right)
       \int_M S\,d\mu.
\end{align*}
Since $M$ is not totally geodesic, $\int_M S\,d\mu>0$.
Dividing by this integral and using $\delta\le n/64$, we obtain
\[
 \int_M S\,d\mu
 \ge\left[n-\delta\left(7+\frac{8\delta}{n}\right)\right]\Vol(M)
 \ge\frac{7n}{8}\Vol(M).
\]
Returning to the preceding estimate, we therefore have
\begin{align*}
 n\Vol(M)-\int_M S\,d\mu
 &\le\left(7+\frac{8\delta}{n}\right)
       \frac{\Vol(M)}{\int_M S\,d\mu}
       \int_M|\nabla A|^2\,d\mu
       \le\frac9n\int_M|\nabla A|^2\,d\mu.
\end{align*}
Finally, integrated Simons' identity also gives
\begin{align*}
 \int_M(S-n)^2\,d\mu
 &=\int_M|\nabla A|^2\,d\mu
   +n\left(n\Vol(M)-\int_M S\,d\mu\right)
   \le10\int_M|\nabla A|^2\,d\mu,
\end{align*}
which proves \eqref{eq:scalar-energy}.
\end{proof}

\begin{lemma}\label{lem:combined-energy}
Let $H=|\nabla A|^2+\frac32(S-n)^2$. If $S\le n+1$, then
\begin{equation}\label{eq:H-subsolution}
 \Delta H\ge-\left(4n+\frac{4(n-2)}{n(n+4)}\right)H.
\end{equation}
Under the assumptions of Lemma~\ref{lem:scalar-energy}, one also has
\begin{equation}\label{eq:H-integral}
 \int_MH\,d\mu\le16\int_M|\nabla A|^2\,d\mu.
\end{equation}
\end{lemma}
\begin{proof}
Simons' identity gives
\[
 \frac12\Delta(S-n)^2
 =|\nabla S|^2+2(S-n)|\nabla A|^2-2S(S-n)^2.
\]
Adding $3/2$ times this identity to \eqref{eq:peng-terng} and using
\eqref{eq:Gamma-PT}, we obtain
\begin{align*}
 \frac12\Delta H
 &=|\nabla^2A|^2+(2S-n+3)|\nabla A|^2
   -3(\mathcal A-2\mathcal B)-3S(S-n)^2\\
 &\ge|\nabla^2A|^2
   +\bigl((2-\Gamma_n)S-n+3\bigr)|\nabla A|^2
   -3S(S-n)^2.
\end{align*}
Cheng--Ishikawa's estimate \cite[Proposition~1]{ChengIshikawa1999},
written there using $f_3=\sum_i\kappa_i^3$ and
$f_4=\sum_i\kappa_i^4$, reads
\[
 |\nabla^2A|^2
 \ge\frac32(Sf_4-f_3^2-2S^2+nS)
   +\frac{3S(S-n)^2}{2(n+4)}.
\]
The identity
\[
 \sum_{i,j}(\kappa_i-\kappa_j)^2(1+\kappa_i\kappa_j)^2
 =2(Sf_4-f_3^2-2S^2+nS)
\]
puts this in the equivalent form
\[
 |\nabla^2A|^2
 \ge\frac34\sum_{i,j}(\kappa_i-\kappa_j)^2(1+\kappa_i\kappa_j)^2
   +\frac{3S(S-n)^2}{2(n+4)}.
\]
Since $\sum_i\kappa_i=0$ and $\sum_i\kappa_i^2=S$, we have
\[
 \sum_{i,j}(\kappa_i-\kappa_j)^2=2nS,
 \qquad
 \sum_{i,j}(\kappa_i-\kappa_j)^2(1+\kappa_i\kappa_j)=2S(n-S).
\]
The Cauchy--Schwarz inequality therefore gives, when $S>0$,
\[
 \sum_{i,j}(\kappa_i-\kappa_j)^2(1+\kappa_i\kappa_j)^2
 \ge\frac{[2S(n-S)]^2}{2nS}
 =\frac{2S(S-n)^2}{n}.
\]
This inequality is also immediate when $S=0$. Consequently,
\[
 |\nabla^2A|^2
 \ge\frac{3(n+2)}{n(n+4)}S(S-n)^2.
\]
Substituting this lower bound above yields
\[
 \frac12\Delta H
 \ge\bigl((2-\Gamma_n)S-n+3\bigr)|\nabla A|^2
 -3\left(1-\frac{n+2}{n(n+4)}\right)S(S-n)^2.
\]
Using $\Gamma_n<3$ and $0\le S\le n+1$, we conclude that
\begin{align*}
 \frac12\Delta H
 &\ge-(2n-2)|\nabla A|^2
   -3(n+1)\left(1-\frac{n+2}{n(n+4)}\right)(S-n)^2\\
 &\ge-2(n+1)\left(1-\frac{n+2}{n(n+4)}\right)H.
\end{align*}
Here the last step uses
$2(n+1)(1-(n+2)/(n(n+4)))=2n+2(n-2)/(n(n+4))>2n-2$.
This proves \eqref{eq:H-subsolution}, and \eqref{eq:H-integral}
follows from \eqref{eq:scalar-energy}.
\end{proof}
\subsection{A mean-value estimate in the sphere}

\begin{lemma}\label{lem:spherical-mean-value}
Let $M^n\subset\Sph^{n+1}(1)$, $n\ge3$, be smooth, closed, embedded,
and minimal. Suppose $f\ge0$ is smooth and
\[
 \Delta_M f\ge-\lambda_n f,\qquad
 \lambda_n:=4n+\frac{4(n-2)}{n(n+4)}.
\]
Then
\begin{equation}\label{eq:spherical-mean-value}
 \sup_M f\le\mathcal P_n\int_M f\,d\mu,
 \qquad\mathcal P_n:=\frac{c_n}{\Vol(\Sph^n(1))},
\end{equation}
where
\begin{equation}\label{eq:spherical-mean-value-constant}
 c_n:=
 \begin{cases}
 \displaystyle \frac{64(n+1)(n+3)(n+5)(n+7)(n+9)(n+11)}
 {63(n+12)(n+14)(n+16)},&3\le n\le5,\\[7pt]
 \displaystyle \frac{64(n+1)(n+3)(n+5)(n+7)(n+9)(n+11)(n+13)}
 {315(n+14)(n+16)(n+18)},&n\ge6.
 \end{cases}
\end{equation}
\end{lemma}

\begin{proof}
Fix $x_0\in M$, put
$y=X(x_0)\in\Sph^{n+1}(1)$, and let
\[
 t(x)=\langle X(x),y\rangle,\qquad z(x)=1+t(x).
\]
Minimality in the unit sphere gives
\begin{equation}\label{eq:spherical-coordinate-identities}
 \Delta_M t=-nt,\qquad |\nabla_Mt|^2\le1-t^2.
\end{equation}
For each integer $k\ge0$, write
$A_k=\int_M z^k f\,d\mu$.  For $k\ge2$, the identities above imply
\begin{align*}
 \Delta_M z^k
 &= -kn t\,z^{k-1}+k(k-1)z^{k-2}|\nabla_Mt|^2\\
 &\le k\bigl(n+2k-2-(n+k-1)z\bigr)z^{k-1}.
\end{align*}
Integration by parts and $\Delta_M f\ge-\lambda_n f$ yield
\begin{equation}\label{eq:spherical-moment-recurrence}
 \bigl[k(n+k-1)-\lambda_n\bigr]A_k
 \le k(n+2k-2)A_{k-1}.
\end{equation}

Let $e\in\Sph^n(1)$ be fixed and denote by
\[
 B_k=\int_{\Sph^n(1)}(1+\langle\omega,e\rangle)^k\,d\sigma(\omega)
\]
the corresponding moments on the standard unit $n$-sphere.  The
coordinate identities in \eqref{eq:spherical-coordinate-identities}
are equalities for $\Sph^n(1)$. Integrating there with $f\equiv1$
gives
\begin{equation}\label{eq:spherical-model-moments}
 B_0=\Vol(\Sph^n(1)),\qquad
 \frac{B_k}{B_{k-1}}=\frac{n+2k-2}{n+k-1}\quad(k\ge1).
\end{equation}
Choose $(\ell,k_0)=(3,9)$ for $3\le n\le5$, and
$(\ell,k_0)=(4,10)$ for $n\ge6$.  Directly from the value of
$\lambda_n$, one has $\lambda_n<\ell(n+\ell-1)$.
For $k>\ell$, division of \eqref{eq:spherical-moment-recurrence}
by \eqref{eq:spherical-model-moments} therefore gives
\[
 \frac{A_k}{B_k}
 \le\frac{k(n+k-1)}{(k-\ell)(n+k+\ell-1)}
       \frac{A_{k-1}}{B_{k-1}}.
\]
Fix an integer $N>k_0$. Iterating from $k=k_0+1$ to $k=N$
and telescoping, we obtain
\begin{align*}
 \frac{A_N}{B_N}
 &\le\frac{A_{k_0}}{B_{k_0}}
   \prod_{j=0}^{\ell-1}
    \frac{(N-j)(n+k_0+j)}{(k_0-j)(n+N+j)}\\
 &\le\frac{2^{k_0}}{B_{k_0}}
   \prod_{j=0}^{\ell-1}\frac{n+k_0+j}{k_0-j}
   \int_M f\,d\mu.
\end{align*}
In the last step we used $0\le z\le2$ and
$(N-j)/(n+N+j)\le1$. We now let $N\to\infty$ through integers.

We first justify the localization of $A_N$ near $x_0$.
Since $X$ is an embedding, $z(x)=2$ holds precisely at $x=x_0$.
Choose a geodesic normal coordinate neighborhood
$U=\exp_{x_0}(B_r(0))$ and some $\eta>0$ such that
$z\le2-\eta$ on $M\setminus U$. Thus
\begin{equation}\label{eq:spherical-localization-away}
 0\le\int_{M\setminus U}z^Nf\,d\mu
 \le(2-\eta)^N\int_M f\,d\mu
 =o(2^NN^{-n/2})\qquad(N\to\infty).
\end{equation}
In normal coordinates $v$ centered at $x_0$, differentiating
$|X|^2=1$ and using that $X$ is an isometric immersion gives
\[
 z(0)=2,\quad \partial_i z(0)=0,\quad
 \partial_i\partial_jz(0)=-\delta_{ij}.
\]
Consequently, as $v\to0$,
\begin{equation}\label{eq:spherical-localization-local}
 z(v)=2-\frac{|v|^2}{2}+O(|v|^3),\qquad
 d\mu=(1+O(|v|^2))\,dv,\qquad
 f(v)=f(x_0)+o(1).
\end{equation}
By shrinking $r$ if necessary, we may also assume
$0\le z(v)/2\le1-|v|^2/8$ for $|v|<r$.
With the change of variables $w=\sqrt N\,v/2$, we have,
for each fixed $w\in\R^n$,
\[
 \left(\frac{z(2w/\sqrt N)}2\right)^N
 =\left(1-\frac{|w|^2}{N}+O(N^{-3/2}|w|^3)\right)^N
 \longrightarrow e^{-|w|^2}.
\]
Furthermore, on $|w|<r\sqrt N/2$,
\[
 0\le\left(\frac{z(2w/\sqrt N)}2\right)^N
 \le e^{-|w|^2/2}.
\]
Since $f$ and the volume density are bounded on $U$, the
integrable Gaussian majorant allows us to apply dominated
convergence after extending the rescaled integrand by zero
outside $|w|<r\sqrt N/2$. It follows that
\begin{align}
 \lim_{N\to\infty}
 \frac{A_N}{2^N(4\pi/N)^{n/2}}
 &=\pi^{-n/2}\int_{\R^n}e^{-|w|^2}f(x_0)\,dw
 =f(x_0).\label{eq:spherical-localization-A}
\end{align}
Here the contribution from $M\setminus U$ vanishes by
\eqref{eq:spherical-localization-away}.

The same argument on the standard sphere, with
$z_{\mathrm{rd}}(\omega)=1+\langle\omega,e\rangle$ and $f\equiv1$,
yields
\begin{equation}\label{eq:spherical-localization-B}
 \lim_{N\to\infty}\frac{B_N}{2^N(4\pi/N)^{n/2}}=1.
\end{equation}
Indeed, $e$ is the unique maximum point of $z_{\mathrm{rd}}$,
and in geodesic normal coordinates at $e$ its expansion is
$2-|v|^2/2+O(|v|^3)$.
Combining \eqref{eq:spherical-localization-A} and
\eqref{eq:spherical-localization-B} gives
\[
 \lim_{N\to\infty}\frac{A_N}{B_N}=f(x_0).
\]
Taking this limit in the preceding moment inequality therefore gives
\begin{equation}\label{eq:spherical-localization-mean}
 f(x_0)\le\frac{2^{k_0}}{B_{k_0}}
   \prod_{j=0}^{\ell-1}\frac{n+k_0+j}{k_0-j}
   \int_M f\,d\mu.
\end{equation}
Finally,
\eqref{eq:spherical-model-moments} gives
\[
 \frac{B_{k_0}}{\Vol(\Sph^n(1))}
 =\prod_{k=1}^{k_0}\frac{n+2k-2}{n+k-1}.
\]
For the two choices of $(\ell,k_0)$, the coefficient
\[
 \frac{2^{k_0}\Vol(\Sph^n(1))}{B_{k_0}}
 \prod_{j=0}^{\ell-1}\frac{n+k_0+j}{k_0-j}
\]
simplifies to $c_n$ in \eqref{eq:spherical-mean-value-constant}.
Since $x_0$ was arbitrary, \eqref{eq:spherical-mean-value} follows.
\end{proof}

\subsection{Uniform derivative bounds}

Define
\[
 E_n:=\bigl(16\mathcal P_n(n+1)V_n^0\bigr)^{1/2}.
\]

\begin{proposition}\label{prop:global-gradient}
Suppose $M$ is not totally geodesic and
\begin{equation}\label{eq:upper-pinching-delta}
 S_{\max}\le n+\delta,\qquad0<\delta\le\min\{1,n/64\}.
\end{equation}
Then
\begin{equation}\label{eq:sup-gradA-general}
 \sup_M|\nabla A|^2
 \le16\mathcal P_n\int_M|\nabla A|^2\,d\mu,
\end{equation}
and
\begin{equation}\label{eq:sup-gradA-delta}
 \sup_M|\nabla A|\le E_n\sqrt\delta.
\end{equation}
Moreover,
\begin{equation}\label{eq:E2-polynomial}
 E_n^2\le192n^5.
\end{equation}
\end{proposition}

\begin{proof}
Apply Lemma~\ref{lem:spherical-mean-value} to $H$ and use
Lemma~\ref{lem:combined-energy}. Since $|\nabla A|^2\le H$, this gives
\eqref{eq:sup-gradA-general}. Simons' identity and the volume bound give
\[
 \int_M|\nabla A|^2\,d\mu=\int_MS(S-n)\,d\mu
 \le(n+1)V_n^0\delta,
\]
which proves \eqref{eq:sup-gradA-delta}.

Put $V_n:=\Vol(\Sph^n(1))$ and
\[
 K_n:=\sqrt{n+1}\frac{V_{n+1}}{V_n}.
\]
The standard formula for the volume of a unit sphere gives
\[
 K_3=\frac83,\qquad K_4=\frac{3\pi\sqrt5}{8}<\frac83,
 \qquad
 \frac{K_{n+2}}{K_n}=\frac{\sqrt{(n+1)(n+3)}}{n+2}<1.
\]
Consequently $K_n\le8/3$ for all $n\ge3$.  By the definitions
of $\mathcal P_n$, $V_n^0$, and $E_n$,
\begin{equation}\label{eq:E2-spherical-identity}
 E_n^2=64(n+1)K_nc_n\le\frac{512}{3}(n+1)c_n.
\end{equation}
We claim that
\begin{equation}\label{eq:spherical-cn-polynomial}
 c_n\le\frac{9n^5}{8(n+1)}\qquad(n\ge3).
\end{equation}
For $n=3,4,5$, the formula in
\eqref{eq:spherical-mean-value-constant} gives respectively
\[
 c_3=\frac{65536}{969},\qquad
 c_4=\frac{715}{6},\qquad
 c_5=\frac{1310720}{6783},
\]
and each satisfies \eqref{eq:spherical-cn-polynomial}.
For real $x\ge6$, use the second expression in
\eqref{eq:spherical-mean-value-constant} to compute
\begin{align*}
 \frac{d}{dx}\log\frac{c_x}{x^4}
 &=-\sum_{j=0}^{3}\frac{2j+1}{x(x+2j+1)}
   +\sum_{j=0}^{2}\frac{5}{(x+9+2j)(x+14+2j)}\\
 &\le-\frac{16}{x(x+7)}
       +\frac{15}{(x+9)(x+14)}<0.
\end{align*}
Therefore
\[
 \frac{c_n}{n^4}\le\frac{c_6}{6^4}
 =\frac{4199}{6480}<\frac23
 \le\frac{9n}{8(n+1)}\qquad(n\ge6),
\]
which proves \eqref{eq:spherical-cn-polynomial}. Substituting it
into \eqref{eq:E2-spherical-identity} yields
$E_n^2\le192n^5$, as required.
\end{proof}
\subsection{Weighted point selection}

The following weighted selection argument is the hypersurface analogue of
the argument used by Li--Zhao in higher codimension
\cite[Lemma~3.1]{LiZhaoGap2026}.
For $t\in\R$, write $t_+=\max\{t,0\}$.

\begin{lemma}\label{lem:weighted-selection}
Assume that $M$ is embedded and not totally geodesic and that
\eqref{eq:upper-pinching-delta} holds.  Then there is a point
$x_*\in M$ with $S(x_*)>0$ such that
\begin{equation}\label{eq:weighted-selection}
 |\nabla^2A|^2(x_*)+S(x_*)(n-S(x_*))_+
 \le L_n^{\mathrm{sel}}\delta S(x_*).
\end{equation}
At the same point,
\begin{equation}\label{eq:selected-S-hess}
 \left|S(x_*)-n\right|\le L_n^{\mathrm{sel}}\delta,
 \qquad
 |\nabla^2A|(x_*)\le
 \sqrt{L_n^{\mathrm{sel}}(n+1)}\,\sqrt\delta.
\end{equation}
\end{lemma}

\begin{proof}
Split the signed Simons integral into
\[
 P=\int_{\{S\ge n\}}S(S-n)\dd\mu,
 \qquad
 N=\int_{\{S<n\}}S(n-S)\dd\mu.
\]
Equation \eqref{eq:simons-integrated} gives
$\int_M|\nabla A|^2\dd\mu=P-N\ge0$, so
\[
 N\le P\le\delta\int_{\{S\ge n\}}S\dd\mu
 \le\delta\int_M S\dd\mu.
\]
Together with \eqref{eq:hessA-L2-sharp}, this yields
\begin{align*}
 &\int_M\left[|\nabla^2A|^2+S(n-S)_+\right]\dd\mu\\
 &\qquad\le(a_n^\nabla+1)P
 \le L_n^{\mathrm{sel}}\delta\int_M S\dd\mu.
\end{align*}
Since $\int_M S\dd\mu>0$, weighted averaging with respect to
$S\dd\mu$ supplies $x_*$ and proves \eqref{eq:weighted-selection}.
Dividing its second summand by $S(x_*)$ gives
$(n-S(x_*))_+\le L_n^{\mathrm{sel}}\delta$; the reverse deviation is
bounded by $S_{\max}-n\le\delta$.  This proves the first estimate in
\eqref{eq:selected-S-hess}, and the second follows from
$S(x_*)\le n+1$.
\end{proof}

\section{Algebraic Clifford clustering and propagation}\label{sec:clustering}

Define
\begin{equation}\label{eq:Omega-initial}
 \Omega_{0,n}:=4\sqrt{5+\Gamma_n}\,(n+1)+4\sqrt{n+4}\,E_n,
\end{equation}
and set
\begin{equation}\label{eq:delta-spectral}
 \delta_n^{\mathrm{sp}}
 :=\min\left\{
 \frac18,\,
 \frac n{64},\,
 \frac{n}{2L_n^{\mathrm{sel}}},\,
 \frac{1}{64(5+\Gamma_n)(n^2-1)^2},\,
 \frac{1}{4(n-1)\Omega_{0,n}^2}
 \right\}.
\end{equation}
For $p+q=n$, put
\[
\alpha_{p,q}:=\sqrt{\frac qp},
 \qquad
 \beta_{p,q}:=\sqrt{\frac pq}.
\]

\begin{theorem}\label{thm:spectral-stability}
Let $M^n\subset\Sph^{n+1}(1)$, $n\ge3$, be a closed connected embedded
minimal hypersurface which is not totally geodesic.  Suppose
\[
S_{\max}\le n+\delta,
 \qquad
 0<\delta\le\delta_n^{\mathrm{sp}}.
\]
Then there are integers $p,q\ge1$, $p+q=n$, such that at every point of
$M$, the shape operator has exactly $p$ positive and $q$ negative
eigenvalues and
\begin{equation}\label{eq:spectral-clustering}
 \spec(A)
 \subset
 [\alpha_{p,q}-\Omega_{0,n}\sqrt\delta,
  \alpha_{p,q}+\Omega_{0,n}\sqrt\delta]
 \cup
 [-\beta_{p,q}-\Omega_{0,n}\sqrt\delta,
  -\beta_{p,q}+\Omega_{0,n}\sqrt\delta].
\end{equation}
The distance between these two intervals is at least one.
\end{theorem}

\begin{proof}
The threshold \eqref{eq:delta-spectral} implies $\delta\le\min\{1,n/64\}$, so all preceding analytic estimates apply.
Let $x_*$ be supplied by Lemma~\ref{lem:weighted-selection}.  The third
entry in \eqref{eq:delta-spectral} and
\eqref{eq:selected-S-hess} give
\begin{equation}\label{eq:selected-S-half}
 S(x_*)\ge\frac n2.
\end{equation}
At $x_*$, Ricci commutation, the Gauss equation
$R_{ijij}=1+\kappa_i\kappa_j$, and
\eqref{eq:selected-S-hess} imply, in a principal frame,
\begin{align*}
 |(\kappa_i-\kappa_j)(1+\kappa_i\kappa_j)|
 &=|h_{ij;ij}-h_{ij;ji}|\\
 &\le2|\nabla^2A|
 \le2\sqrt{5+\Gamma_n}\,(n+1)\sqrt\delta.
\end{align*}

Write, at $x_*$,
\[
 P=\max_i\kappa_i,\qquad N=-\min_i\kappa_i.
\]
Minimality gives $\sum_i\kappa_i=0$, while
\eqref{eq:selected-S-half} gives $\sum_i\kappa_i^2=S(x_*)\ge n/2>0$.
Thus at least one eigenvalue is positive and at least one is negative,
so $P,N>0$ and each sign occurs at most $n-1$ times. Consequently,
\[
 P\le\sum_{\kappa_i>0}\kappa_i
   =\sum_{\kappa_i<0}|\kappa_i|\le(n-1)N,
\]
and, by the same argument,
\[
 N\le\sum_{\kappa_i<0}|\kappa_i|
   =\sum_{\kappa_i>0}\kappa_i\le(n-1)P.
\]
On the other hand, $|\kappa_i|\le\max\{P,N\}$ for every $i$, and hence
\[
 \frac n2\le S(x_*)=\sum_i\kappa_i^2
 \le n\max\{P,N\}^2.
\]
It follows that $\max\{P,N\}\ge1/\sqrt2$. Combining this with the
preceding two inequalities gives
\[
 \min\{P,N\}\ge\frac{\max\{P,N\}}{n-1}
 \ge\frac1{\sqrt2(n-1)}\ge\frac1{2(n-1)}.
\]
In particular, both $P$ and $N$ satisfy the required lower bound.

The fourth entry in \eqref{eq:delta-spectral} gives
\[
 2\sqrt{5+\Gamma_n}\,(n+1)\sqrt\delta\le\frac1{4(n-1)}.
\]
A zero eigenvalue would give $P\le1/[4(n-1)]$ by the preceding
commutator bound, contradicting $P\ge1/[2(n-1)]$.
Applying that bound to $P$ and each positive eigenvalue, and to $-N$
and each negative eigenvalue, shows that
\begin{align*}
 \kappa_i&\in[P-2\sqrt{5+\Gamma_n}\,(n+1)\sqrt\delta,P]
      &&(\kappa_i>0),\\
 |\kappa_i|&\in[N-2\sqrt{5+\Gamma_n}\,(n+1)\sqrt\delta,N]
      &&(\kappa_i<0).
\end{align*}
Let $p,q$ denote the positive and negative multiplicities at $x_*$.
Let $\mu_+$ be the mean of the positive eigenvalues and $\mu_-$
the mean of the absolute values of the negative eigenvalues. Thus
$p\mu_+=q\mu_-$. Write
\[
 \mathscr V=\sum_{\kappa_i>0}(\kappa_i-\mu_+)^2
   +\sum_{\kappa_i<0}(|\kappa_i|-\mu_-)^2.
\]
The variance of numbers in an interval is at most one quarter of
the squared interval length. Hence
\[
 \mathscr V\le n(5+\Gamma_n)(n+1)^2\delta,
\]
while the exact identities for the trace and squared norm give
\[
 S-\mathscr V=p\mu_+^2+q\mu_-^2,
 \qquad
 \mu_+=\sqrt{\frac qp}\sqrt{\frac{S-\mathscr V}{n}},
 \qquad
 \mu_-=\sqrt{\frac pq}\sqrt{\frac{S-\mathscr V}{n}}.
\]
The quantity $S-\mathscr V$ is positive. Using
$|\sqrt t-1|\le|t-1|$ for $t\ge0$ therefore yields
\begin{align*}
 \max\left\{\left|\mu_+-\sqrt{\frac qp}\right|,
             \left|\mu_--\sqrt{\frac pq}\right|\right\}
 &\le\sqrt{n-1}\left(\frac{L_n^{\mathrm{sel}}\delta}{n}
                  +(5+\Gamma_n)(n+1)^2\delta\right)\\
 &=\sqrt{n-1}(5+\Gamma_n)(n+1)^2
       \left(1+\frac1{n(n+1)}\right)\delta\\
 &\le\frac{1+1/[n(n+1)]}{8\sqrt{n-1}}
       \sqrt{5+\Gamma_n}\,(n+1)\sqrt\delta\\
 &<\sqrt{5+\Gamma_n}\,(n+1)\sqrt\delta.
\end{align*}
Here we used $L_n^{\mathrm{sel}}=(5+\Gamma_n)(n+1)$ and the fourth
entry in \eqref{eq:delta-spectral}.
Each eigenvalue differs from its corresponding group mean by at most
$2\sqrt{5+\Gamma_n}\,(n+1)\sqrt\delta$.
Combining these two estimates proves \eqref{eq:spectral-clustering}
at $x_*$ with $\Omega_{0,n}$ replaced by
$4\sqrt{5+\Gamma_n}\,(n+1)$.
We now propagate the selected-point estimates to all of $M$.
Fix $x\ne x_*$, and let $\gamma:[0,\ell]\to M$ be a unit-speed
minimizing geodesic with $\gamma(0)=x_*$ and $\gamma(\ell)=x$.
Thus $\ell=\dist_M(x_*,x)\le\diam(M)$.
For $0\le t\le\ell$, let
$\mathcal P_t:T_{x_*}M\to T_{\gamma(t)}M$ be parallel transport along
$\gamma|_{[0,t]}$, and write $\mathcal P_\gamma=\mathcal P_\ell$.
In a parallel orthonormal frame along $\gamma$, differentiation gives
\[
 \frac{d}{dt}
 \bigl(\mathcal P_t^{-1}A(\gamma(t))\mathcal P_t\bigr)
 =\mathcal P_t^{-1}
   \bigl(\nabla_{\dot\gamma(t)}A\bigr)\mathcal P_t.
\]
All endomorphisms in this identity act on the fixed space $T_{x_*}M$.
Since parallel transport is an isometry, integration gives
\begin{align*}
 \left|A(x)-\mathcal P_\gamma A(x_*)\mathcal P_\gamma^{-1}\right|
 &=\left|\mathcal P_\gamma^{-1}A(x)\mathcal P_\gamma-A(x_*)\right|\\
 &\le\int_0^\ell
       \left|\nabla_{\dot\gamma(t)}A\right|\,dt\\
 &\le\int_0^\ell|\nabla A|(\gamma(t))\,dt\\
 &\le\ell E_n\sqrt\delta
 \le4\sqrt{n+4}\,E_n\sqrt\delta.
\end{align*}
The last line uses Proposition~\ref{prop:global-gradient} and
Corollary~\ref{cor:polynomial-diameter}.

At each point $y$, list the eigenvalues of $A(y)$ with multiplicity in
increasing order as $\kappa_1(y)\le\cdots\le\kappa_n(y)$.
The isometry $\mathcal P_\gamma$ preserves the eigenvalues of
$A(x_*)$ under conjugation. Weyl's eigenvalue inequality and the fact
that the operator norm is bounded by the Hilbert--Schmidt norm
therefore imply, for every $1\le j\le n$,
\begin{align*}
 |\kappa_j(x)-\kappa_j(x_*)|
 &\le\left\|A(x)-\mathcal P_\gamma A(x_*)\mathcal P_\gamma^{-1}
       \right\|_{\mathrm{op}}\\
 &\le4\sqrt{n+4}\,E_n\sqrt\delta.
\end{align*}
At $x_*$, the first $q$ eigenvalues are negative and the remaining $p$
are positive. The selected-point estimates proved above give
\[
 \begin{aligned}
 |\kappa_j(x_*)+\beta_{p,q}|
 &\le4\sqrt{5+\Gamma_n}\,(n+1)\sqrt\delta,
 &&1\le j\le q,\\
 |\kappa_j(x_*)-\alpha_{p,q}|
 &\le4\sqrt{5+\Gamma_n}\,(n+1)\sqrt\delta,
 &&q+1\le j\le n.
 \end{aligned}
\]
Combining these bounds with the preceding comparison and
\eqref{eq:Omega-initial}, the triangle inequality yields
\[
 \begin{aligned}
 |\kappa_j(x)+\beta_{p,q}|&\le\Omega_{0,n}\sqrt\delta,
 &&1\le j\le q,\\
 |\kappa_j(x)-\alpha_{p,q}|&\le\Omega_{0,n}\sqrt\delta,
 &&q+1\le j\le n.
 \end{aligned}
\]
This proves \eqref{eq:spectral-clustering} at $x$; the same inclusion
at $x_*$ was already established.

It remains to check the signs and separation of these intervals.
The last entry in \eqref{eq:delta-spectral} gives
\[
 \Omega_{0,n}\sqrt\delta\le\frac1{2\sqrt{n-1}}.
\]
Since $1\le p,q\le n-1$, both
$\alpha_{p,q}=\sqrt{q/p}$ and $\beta_{p,q}=\sqrt{p/q}$
are at least $1/\sqrt{n-1}$. Hence
\[
 \alpha_{p,q}-\Omega_{0,n}\sqrt\delta
 \ge\frac1{2\sqrt{n-1}}>0,
 \qquad
 -\beta_{p,q}+\Omega_{0,n}\sqrt\delta
 \le-\frac1{2\sqrt{n-1}}<0.
\]
Thus the first $q$ ordered eigenvalues of $A(x)$ are negative and the
remaining $p$ are positive. Since $x$ was arbitrary, these
multiplicities hold throughout $M$.
Finally, $p+q=n$ and $pq\le n^2/4$ give
\begin{align*}
 \alpha_{p,q}+\beta_{p,q}-2\Omega_{0,n}\sqrt\delta
 &=\frac n{\sqrt{pq}}-2\Omega_{0,n}\sqrt\delta\\
 &\ge2-\frac1{\sqrt{n-1}}\ge1.
\end{align*}
The left-hand side is the distance between the negative and positive
intervals, completing the proof.
\end{proof}

\section{A fixed ambient splitting and radial identification}\label{sec:graph}

Let $p,q$ be supplied by Theorem~\ref{thm:spectral-stability}.
After reversing $\nu$ and interchanging the two clusters if necessary,
assume $p\le q$ for the rest of the proof, and put
\[
a=\sqrt{\frac pn},\qquad b=\sqrt{\frac qn},
 \qquad \alpha=\frac ba,\qquad\beta=\frac ab.
\]
Let
$E_+$ and $E_-$ be the positive and negative spectral subbundles of $A$.
They are smooth because the two clusters are separated. For a linear
subspace $W\subset\R^{n+2}$, let $P_W$ denote the Euclidean orthogonal
projection onto $W$. Define
\begin{equation*}
 T_{0,n}^{\mathrm{spl}}
 :=4\sqrt{n+4}\,\sqrt{2\Omega_{0,n}^2+4E_n^2}.
\end{equation*}

\begin{lemma}\label{lem:fixed-splitting}
Under the hypotheses of Theorem~\ref{thm:spectral-stability}, there are orthogonal subspaces
\[
\R^{n+2}=W_+\oplus W_-,
 \qquad \dim W_+=p+1,\quad \dim W_-=q+1,
\]
such that, if $\Pi_+(x)$ is the orthogonal projection onto
\[
\mathcal W_+(x):=\operatorname{span}\{aX-b\nu\}\oplus E_+(x),
\]
then
\begin{equation}\label{eq:fixed-projection-bound}
 \sup_{x\in M}\norm{\Pi_+(x)-P_{W_+}}_{\mathrm{op}}
 \le T_{0,n}^{\mathrm{spl}}\sqrt\delta.
\end{equation}
The complementary projections satisfy the same estimate.
\end{lemma}

\begin{proof}
Let $P_+$ and $P_-$ be the intrinsic orthogonal projections onto
$E_+$ and $E_-$. These act on $TM$, whereas the moving projections
$\Pi_\pm$ act on the ambient Euclidean space; the notation
$P_{W_\pm}$ is reserved for projections onto fixed ambient subspaces.
We first justify the derivative estimate for $P_+$.
Differentiating $P_+^2=P_+$ shows that $\nabla_ZP_+$ has zero
diagonal blocks with respect to $TM=E_+\oplus E_-$.
It is self-adjoint because $P_+$ is self-adjoint.
Differentiating $AP_+=P_+A$ and evaluating in an orthonormal principal
frame therefore gives
\[
 \langle(\nabla_ZP_+)e_i,e_j\rangle
 =\frac{\langle(\nabla_ZA)e_i,e_j\rangle}{\kappa_i-\kappa_j},
 \qquad \kappa_i>0>\kappa_j.
\]
By Theorem~\ref{thm:spectral-stability}, $\kappa_i-\kappa_j\ge1$.
Thus, in Hilbert--Schmidt norm,
\[
 |\nabla_ZP_+|^2
 =2\sum_{\kappa_i>0>\kappa_j}
   \frac{|\langle(\nabla_ZA)e_i,e_j\rangle|^2}
        {(\kappa_i-\kappa_j)^2}
 \le2|\nabla_ZA|^2
 \le2|\nabla A|^2|Z|^2.
\]
For any local section $Y$ of $E_+$, differentiating $P_+Y=Y$ gives
$P_-\nabla_ZY=P_-(\nabla_ZP_+)Y$. Proposition~\ref{prop:global-gradient}
consequently implies
\[
 |P_-\nabla_ZY|
 \le2E_n\sqrt\delta\,|Z|\,|Y|.
\]

Set
\[
 U=aX-b\nu,\qquad V=bX+a\nu.
\]
Since $a^2+b^2=1$ and $X,\nu$ are orthonormal, so are $U,V$.
Moreover,
\[
 \mathcal W_+=\operatorname{span}\{U\}\oplus E_+,
 \qquad
 \mathcal W_-:=\mathcal W_+^\perp
 =\operatorname{span}\{V\}\oplus E_-,
\]
and both sums are orthogonal. The identities $D_ZX=Z$ and
$D_Z\nu=-AZ$ give
\begin{equation}\label{eq:DU-DV}
 D_ZU=(aI+bA)Z,\qquad D_ZV=(bI-aA)Z.
\end{equation}

For a tangent field $Y$, the Euclidean Gauss formula is
\[
 D_ZY=\nabla_ZY+\langle AZ,Y\rangle\nu-\langle Z,Y\rangle X.
\]
If $Y$ is a section of $E_+$, then $a\alpha=b$ and the positive
spectral cluster in Theorem~\ref{thm:spectral-stability} yield
\begin{align*}
 |\langle D_ZY,V\rangle|
 &=|a\langle AZ,Y\rangle-b\langle Z,Y\rangle|\\
 &=a|\langle Z,(A-\alpha I)Y\rangle|\\
 &\le a\Omega_{0,n}\sqrt\delta\,|Z|\,|Y|
 \le\Omega_{0,n}\sqrt\delta\,|Z|\,|Y|.
\end{align*}
Similarly, $b\beta=a$, \eqref{eq:DU-DV}, and the negative cluster give
\begin{align*}
 |P_-D_ZU|
 &=b|(A+\beta I)P_-Z|\\
 &\le b\Omega_{0,n}\sqrt\delta\,|P_-Z|
 \le\Omega_{0,n}\sqrt\delta\,|Z|.
\end{align*}
Here $P_-$ commutes with $A$ because it is a spectral projection.

We next relate these estimates to the derivative of the ambient
projection. Fix a point $x\in M$ and $Z\in T_xM$, and write
$\Pi_-=I-\Pi_+$. For $w\in\mathcal W_+(x)$, choose a local section
$\widetilde w$ of $\mathcal W_+$ with $\widetilde w(x)=w$, and define
\[
 B_Z:\mathcal W_+(x)\longrightarrow\mathcal W_-(x),
 \qquad
 B_Zw:=\Pi_-(x)D_Z\widetilde w(x).
\]
Differentiating $\Pi_+\widetilde w=\widetilde w$ gives
\[
 (D_Z\Pi_+)w+\Pi_+D_Z\widetilde w=D_Z\widetilde w,
 \qquad
 B_Zw=(D_Z\Pi_+)w.
\]
In particular, this definition depends only on $w$, not on its
extension $\widetilde w$.

Since $D_ZU$ is tangent to $M$, it is orthogonal to $V$, and hence
\[
 B_ZU=P_-D_ZU,\qquad
 |B_ZU|\le\Omega_{0,n}\sqrt\delta\,|Z|.
\]
For $Y\in E_+(x)$, extend $Y$ locally as a section of $E_+$.
The Gauss formula and the orthogonal decomposition of $\mathcal W_-$ give
\[
 B_ZY=\langle D_ZY,V\rangle V+P_-\nabla_ZY.
\]
The two terms on the right are orthogonal. Thus the preceding
estimates imply
\begin{align*}
 |B_ZY|^2
 &=|\langle D_ZY,V\rangle|^2+|P_-\nabla_ZY|^2\\
 &\le(\Omega_{0,n}^2+4E_n^2)\delta\,|Z|^2|Y|^2.
\end{align*}
Every $w\in\mathcal W_+(x)$ has a unique decomposition $w=cU+Y$,
where $c\in\R$, $Y\in E_+(x)$, and $|w|^2=c^2+|Y|^2$.
Linearity, the triangle inequality, and Cauchy--Schwarz now give
\begin{align*}
 |B_Z(cU+Y)|
 &\le |c|\,|B_ZU|+|B_ZY|\\
 &\le\sqrt\delta\,|Z|
       \left(\Omega_{0,n}|c|
             +\sqrt{\Omega_{0,n}^2+4E_n^2}\,|Y|\right)\\
 &\le\sqrt{2\Omega_{0,n}^2+4E_n^2}\sqrt\delta\,|Z|
       \sqrt{c^2+|Y|^2}.
\end{align*}
Taking the supremum over $c^2+|Y|^2=1$ therefore bounds
$\|B_Z\|_{\mathrm{op}}$ by
$\sqrt{2\Omega_{0,n}^2+4E_n^2}\sqrt\delta\,|Z|$.

To recover the full derivative $D_Z\Pi_+$, differentiate
$\Pi_+^2=\Pi_+$ and multiply on the left and right by the two
complementary projections. This gives
\[
 \Pi_+(D_Z\Pi_+)\Pi_+=0,\qquad
 \Pi_-(D_Z\Pi_+)\Pi_-=0.
\]
Also, $D_Z\Pi_+$ is self-adjoint, since $\Pi_+$ is an orthogonal
projection. Its restriction to $\mathcal W_+(x)$ is $B_Z$, so in
the orthogonal decomposition
$\R^{n+2}=\mathcal W_+(x)\oplus\mathcal W_-(x)$,
\[
 D_Z\Pi_+
 =\begin{pmatrix}0&B_Z^*\\B_Z&0\end{pmatrix},
 \qquad
 (D_Z\Pi_+)^2
 =\begin{pmatrix}B_Z^*B_Z&0\\0&B_ZB_Z^*\end{pmatrix}.
\]
Here $B_Z^*$ is the adjoint with respect to the Euclidean inner
products on the two subspaces. Both diagonal blocks in the
second matrix have operator norm $\|B_Z\|_{\mathrm{op}}^2$.
Consequently,
\begin{equation}\label{eq:D-Pi}
 \|D_Z\Pi_+\|_{\mathrm{op}}
 =\|B_Z\|_{\mathrm{op}}
 \le\sqrt{2\Omega_{0,n}^2+4E_n^2}\sqrt\delta\,|Z|.
\end{equation}

Finally, fix one point $x_0\in M$ and define the fixed Euclidean
subspaces
\[
 W_+:=\mathcal W_+(x_0),\qquad
 W_-:=W_+^\perp=\mathcal W_-(x_0).
\]
Their dimensions are $p+1$ and $q+1$, respectively, and
$P_{W_+}=\Pi_+(x_0)$.
For $x\ne x_0$, let $\gamma:[0,\ell]\to M$ be a unit-speed
minimizing geodesic from $x_0$ to $x$. All $\Pi_+(\gamma(t))$
are endomorphisms of the same Euclidean space $\R^{n+2}$.
The fundamental theorem of calculus therefore gives
\[
 \Pi_+(x)-P_{W_+}
 =\Pi_+(\gamma(\ell))-\Pi_+(\gamma(0))
 =\int_0^\ell D_{\dot\gamma(t)}\Pi_+\,dt.
\]
Applying \eqref{eq:D-Pi}, using $|\dot\gamma(t)|=1$, and then invoking
Corollary~\ref{cor:polynomial-diameter}, we obtain
\begin{align*}
 \|\Pi_+(x)-P_{W_+}\|_{\mathrm{op}}
 &\le\int_0^\ell
       \|D_{\dot\gamma(t)}\Pi_+\|_{\mathrm{op}}\,dt\\
 &\le\ell\sqrt{2\Omega_{0,n}^2+4E_n^2}\sqrt\delta\\
 &\le4\sqrt{n+4}\sqrt{2\Omega_{0,n}^2+4E_n^2}\sqrt\delta\\
 &=T_{0,n}^{\mathrm{spl}}\sqrt\delta.
\end{align*}
The estimate is immediate for $x=x_0$. Taking the supremum over $M$
proves \eqref{eq:fixed-projection-bound}.
For the complementary projections,
\[
 \Pi_-(x)-P_{W_-}
 =(I-\Pi_+(x))-(I-P_{W_+})
 =-(\Pi_+(x)-P_{W_+}),
\]
so their operator norms are equal and the same estimate follows.
\end{proof}

The associated Clifford hypersurface is
\[
\mathcal C_{p,q}(W_+,W_-)
 :=\{a\xi+b\eta:\ \xi\in\Sph(W_+),\ \eta\in\Sph(W_-)\}.
\]
Here $\Sph(W)$ denotes the unit sphere in $W$. Once the ambient
splitting is fixed, we abbreviate
$\mathcal C_{p,q}(W_+,W_-)$ to $\mathcal C_{p,q}$.
Let $g_0$ be the induced
Clifford product metric and $d\mu_0$ its volume measure.
We use the unit normal $\nu_{\mathrm{Cl}}=-b\xi+a\eta$. Define
\[
t_n^{\mathrm{tub}}:=\frac{1}{4(1+\sqrt{n-1})}.
\]
The normal exponential map is explicitly
\[
 \Psi(a\xi+b\eta,t)
 =(a\cos t-b\sin t)\xi+(b\cos t+a\sin t)\eta.
\]
Both coefficients are positive when
\[
 -\arctan(b/a)<t<\arctan(a/b).
\]
This interval contains $[-t_n^{\mathrm{tub}},t_n^{\mathrm{tub}}]$.
The normalized $W_+$ and $W_-$ components recover $\xi$ and $\eta$,
while their lengths recover $t$ uniquely. Since the differential is
also nonsingular, the normal exponential map is a diffeomorphism onto
its image for $|t|<t_n^{\mathrm{tub}}$.

\begin{lemma}\label{lem:ordered-multisections}
Let $C$ be connected and let $\Sigma\subset C\times(-t_0,t_0)$ be a
connected embedded hypersurface transverse to every interval fiber.  If the
projection $\pi:\Sigma\to C$ is a finite covering, then its degree is one.
\end{lemma}

\begin{proof}
Suppose that the degree is $d$.  Over a simply connected coordinate ball
$U\subset C$, embeddedness and transversality write $\Sigma$ as $d$ disjoint
sections with strictly ordered heights
\[
 u_1<\cdots<u_d.
\]
Continuation along a loop induces a permutation of the sheets.  Since
continuation preserves strict order, the permutation is the identity.  Thus
the monodromy is trivial and the covering is the disjoint union of $d$
global sections.  Connectedness of $\Sigma$ forces $d=1$.
\end{proof}

The radial identification uses only the following algebraic properties
of the moving projection; it does not require a curvature-pinching
assumption.

\begin{lemma}\label{lem:global-radial}
Let $M^n\subset\Sph^{n+1}(1)$, $n\ge3$, be a smooth closed connected
embedded hypersurface with a global unit normal $\nu$.
Fix $1\le p\le q$, $p+q=n$, put $a=\sqrt{p/n}$, $b=\sqrt{q/n}$,
and set $U=aX-b\nu$, $V=bX+a\nu$.
Suppose that $\Pi_+$ is a smooth field of ambient orthogonal
projections of rank $p+1$ satisfying
\begin{equation}\label{eq:adapted-projection}
 \Pi_+U=U,\qquad \Pi_+V=0.
\end{equation}
Let $\R^{n+2}=W_+\oplus W_-$ be an orthogonal splitting with
$\dim W_+=p+1$, $\dim W_-=q+1$, and suppose
\begin{equation}\label{eq:radial-projection-assumption}
 \sup_M\|\Pi_+-P_{W_+}\|_{\mathrm{op}}\le\tau.
\end{equation}
For the projection of Lemma~\ref{lem:fixed-splitting}, one may take
$\tau=T_{0,n}^{\mathrm{spl}}\sqrt\delta$. If
\begin{equation}\label{eq:radial-smallness}
 \tau\le\frac1{80\sqrt n},
\end{equation}
then the map
\[
 \xi(x)=\frac{P_{W_+}X(x)}{|P_{W_+}X(x)|},\qquad
 \eta(x)=\frac{P_{W_-}X(x)}{|P_{W_-}X(x)|},\qquad
 F(x)=a\xi(x)+b\eta(x)
\]
is a diffeomorphism from $M$ onto
$\mathcal C_{p,q}(W_+,W_-)$. If $r=|P_{W_+}X|$ and
$s=|P_{W_-}X|$, then
\begin{equation}\label{eq:r-s-close}
 |r-a|\le2\tau,
 \qquad
 |s-b|\le2\tau.
\end{equation}
Moreover, there is a smooth radial height
$u:\mathcal C_{p,q}\to(-t_n^{\mathrm{tub}},t_n^{\mathrm{tub}})$ such that
\begin{equation}\label{eq:radial-parametrization}
 X(F^{-1}(z))
 =\cos u(z)\,z+\sin u(z)\,\nu_{\mathrm{Cl}}(z),
\end{equation}
and
\begin{equation}\label{eq:radial-C1}
 \norm{u}_{C^0}\le8\tau,
 \qquad
 \norm{du}_{C^0(g_0)}\le\frac{40\tau}{a}.
\end{equation}
Here $\|u\|_{C^0}:=\sup_{z\in\mathcal C_{p,q}}|u(z)|$, and
\[
 \|du\|_{C^0(g_0)}
 :=\sup_{z\in\mathcal C_{p,q}}
    \max_{\substack{v\in T_z\mathcal C_{p,q}\\g_0(v,v)=1}}
    |du_z(v)|.
\]
The inverse differential satisfies $\|dF^{-1}\|_{\mathrm{op}}\le2$. 
Here the norm on the left is the uniform operator norm
\[
 \|dF^{-1}\|_{\mathrm{op}}
 :=\sup_{z\in\mathcal C_{p,q}}
   \max_{\substack{v\in T_z\mathcal C_{p,q}\\g_0(v,v)=1}}
   |d(F^{-1})_z(v)|_{g_M},
\]
where the domain and target carry $g_0$ and $g_M$, respectively.

\end{lemma}

\begin{proof}
The relations \eqref{eq:adapted-projection} and self-adjointness show
that $\Pi_+$ preserves $TM=\operatorname{span}\{U,V\}^{\perp}$.
Define the orthogonal subbundles
$E_+=\operatorname{im}\Pi_+\cap TM$ and
$E_-=\ker\Pi_+\cap TM$, of ranks $p$ and $q$, respectively.
Then
\[
 \operatorname{im}\Pi_+=\operatorname{span}\{U\}\oplus E_+,
 \qquad \ker\Pi_+=\operatorname{span}\{V\}\oplus E_-.
\]
These agree with the preceding spectral subbundles when
$\Pi_+$ is the projection of Lemma~\ref{lem:fixed-splitting}.
Recall that $X=aU+bV$, where $U,V$ are orthonormal.
Since $P_{W_-}=I-P_{W_+}$ and $\Pi_-=I-\Pi_+$,
\eqref{eq:radial-projection-assumption} also bounds
$\|\Pi_--P_{W_-}\|_{\mathrm{op}}$ by $\tau$. Applying these
projection differences to $U$ and $V$ gives
\[
 |P_{W_+}U-U|,\quad |P_{W_+}V|,\quad
 |P_{W_-}V-V|,\quad |P_{W_-}U|\le\tau.
\]
Consequently,
\begin{align*}
 |P_{W_+}X-aU|
 &\le a|P_{W_+}U-U|+b|P_{W_+}V|
 \le(a+b)\tau\le2\tau,\\
 |P_{W_-}X-bV|
 &\le a|P_{W_-}U|+b|P_{W_-}V-V|
 \le(a+b)\tau\le2\tau.
\end{align*}
The reverse triangle inequality proves \eqref{eq:r-s-close}.
Moreover, $a,b\ge n^{-1/2}$ and \eqref{eq:radial-smallness} imply
$2\tau\le a/40$ and $2\tau\le b/40$. In particular,
$r\ge a/2>0$ and $s\ge b/2>0$, so $\xi,\eta$, and $F$ are
smooth and well defined on all of $M$.
The normalized directions satisfy
\[
 |\xi-U|
 =\frac{|P_{W_+}X-rU|}{r}
 \le\frac{|P_{W_+}X-aU|+|a-r|}{r}
 \le\frac{8\tau}{a}.
\]
The same argument for $P_{W_-}X$ gives
\begin{equation}\label{eq:directions-close}
 |\xi-U|\le\frac{8\tau}{a},\qquad
 |\eta-V|\le\frac{8\tau}{b}.
\end{equation}

We first define the height as a function $t$ on $M$.
Orthogonality of $W_+$ and $W_-$ gives $r^2+s^2=|X|^2=1$.
Since $a^2+b^2=1$ as well,
\[
 (ar+bs)^2+(as-br)^2=1,\qquad ar+bs>0.
\]
There is therefore a unique smooth $t:M\to(-\pi/2,\pi/2)$ such that
\[
 \cos t=ar+bs,\qquad \sin t=as-br.
\]
Solving these two equations for $r,s$ yields
\[
 r=a\cos t-b\sin t,\qquad s=b\cos t+a\sin t.
\]
As $X=r\xi+s\eta$, it follows that
\[
 X=\Psi(F,t)=\cos t\,F+\sin t\,\nu_{\mathrm{Cl}}(F).
\]
Furthermore, \eqref{eq:r-s-close} gives
\[
 |\sin t|
 =|a(s-b)-b(r-a)|
 \le2(a+b)\tau\le4\tau<\frac12.
\]
Since $t\in(-\pi/2,\pi/2)$ and $|\sin t|<1/2$, the bound
$|t|=|\arcsin(\sin t)|\le2|\sin t|$ implies
\begin{equation}\label{eq:u-C0}
 |t|\le8\tau\le\frac1{10\sqrt n}
 <\frac1{4(1+\sqrt{n-1})}=t_n^{\mathrm{tub}}.
\end{equation}
For the strict inequality, it is enough to use
$1+\sqrt{n-1}\le2\sqrt n$. Thus $X(M)$ lies in the product tube
on which $\Psi$ is a diffeomorphism.

We now compare tangent spaces. At each $x\in M$, let
\[
 L_x=(W_+\cap\xi^\perp)\oplus(W_-\cap\eta^\perp).
\]
This is the $n$-dimensional tangent space of the parallel Clifford
leaf through $X(x)$; it is also the tangent space of
$\mathcal C_{p,q}(W_+,W_-)$ at $F(x)$, viewed as a Euclidean
linear subspace. For a Euclidean vector $Y$ and linear subspace $L$,
we write $\dist_{\mathrm E}(Y,L):=\inf_{Z\in L}|Y-Z|=|Y-P_LY|$.
For $Y_+\in E_+(x)$, the projection assumption
and $Y_+\perp U$ give
\[
 |P_{W_-}Y_+|\le\tau|Y_+|,\qquad
 |\langle Y_+,\xi\rangle|
 =|\langle Y_+,\xi-U\rangle|
 \le\frac{8\tau}{a}|Y_+|.
\]
The orthogonal complement of $W_+\cap\xi^\perp$ is
$W_-\oplus\operatorname{span}\{\xi\}$. Hence
\begin{align*}
 \dist_{\mathrm E}(Y_+,W_+\cap\xi^\perp)^2
 &=|P_{W_-}Y_+|^2+|\langle Y_+,\xi\rangle|^2\\
 &\le\left(1+\frac{64}{a^2}\right)\tau^2|Y_+|^2.
\end{align*}
Similarly, for $Y_-\in E_-(x)$,
\[
 \dist_{\mathrm E}(Y_-,W_-\cap\eta^\perp)^2
 \le\left(1+\frac{64}{b^2}\right)\tau^2|Y_-|^2.
\]
Every $Y\in T_xM$ has an orthogonal decomposition
$Y=Y_++Y_-$ with $Y_\pm\in E_\pm(x)$. Since $a\le b$,
the triangle inequality followed by Cauchy--Schwarz gives
\begin{align*}
 \dist_{\mathrm E}(Y,L_x)
 &\le\dist_{\mathrm E}(Y_+,W_+\cap\xi^\perp)
       +\dist_{\mathrm E}(Y_-,W_-\cap\eta^\perp)\\
 &\le\sqrt{1+\frac{64}{a^2}}\,\tau
       (|Y_+|+|Y_-|)\\
 &\le\sqrt{2\left(1+\frac{64}{a^2}\right)}\,\tau|Y|
 \le\frac{20\tau}{a}|Y|.
\end{align*}
Here the last inequality follows from $a\le1$.

To compare the tangent projections, put
\[
 N_t=-s\xi+r\eta.
\]
Since $r^2+s^2=1$, the vector $N_t$ is a unit vector orthogonal
to both $X$ and $L_x$, and
\[
 T_{X(x)}\Sph^{n+1}(1)
 =\{v\in\R^{n+2}:\langle v,X(x)\rangle=0\}
 =L_x\oplus\operatorname{span}\{N_t\}.
\]
The hyperplanes $T_xM$ and $L_x$ in $T_{X(x)}\Sph^{n+1}(1)$ have unit normals
$\nu$ and $N_t$, respectively. Their projection difference is
$N_t\otimes N_t-\nu\otimes\nu$. Its operator norm, computed on
the subspace spanned by the two normals, is
$\sqrt{1-\langle\nu,N_t\rangle^2}$. This also equals
$\sup_{Y\in T_xM,\,|Y|=1}|\langle Y,N_t\rangle|$, namely
$\sup_{Y\in T_xM,\,|Y|=1}\dist_{\mathrm E}(Y,L_x)$. Therefore
\begin{equation}\label{eq:tangent-angle}
 \|P_{T_xM}-P_{L_x}\|_{\mathrm{op}}
 \le\frac{20\tau}{a}\le\frac14.
\end{equation}

Let $L_t$ denote the differential of $\Psi(\,\cdot\,,t)$ in the
Clifford variable at $F(x)$, with $t=t(x)$ fixed.
On $W_+\cap\xi^\perp$ and $W_-\cap\eta^\perp$, respectively,
this differential is multiplication by
\[
 c_+(t)=\cos t-\alpha\sin t=\frac ra,\qquad
 c_-(t)=\cos t+\beta\sin t=\frac sb.
\]
Indeed, a tangent vector $a\dot\xi$ to the first factor is
mapped to $r\dot\xi$, and a tangent vector $b\dot\eta$ to the
second factor is mapped to $s\dot\eta$.
Equation~\eqref{eq:r-s-close} and $2\tau\le\min\{a,b\}/40$
show that both factors lie in $[1/2,3/2]$.
Thus $L_t$ is invertible and $\|L_t\|_{\mathrm{op}}\le3/2$.
Also, differentiating $\Psi$ in the height variable gives
$\partial_t\Psi=-s\xi+r\eta=N_t$.

For a unit vector $Z\in T_xM$, differentiate $X=\Psi(F,t)$:
\[
 Z=L_t\,dF_x(Z)+dt_x(Z)N_t.
\]
The two terms on the right belong to the orthogonal subspaces
$L_x$ and $\operatorname{span}\{N_t\}$. Consequently,
\[
 L_t\,dF_x(Z)=P_{L_x}Z,\qquad
 dt_x(Z)=\langle Z,N_t\rangle.
\]
The tangent-space estimate above yields
$|dt_x(Z)|\le20\tau/a$ and
\[
 |P_{L_x}Z|
 \ge |Z|-|Z-P_{L_x}Z|
 \ge1-\frac{20\tau}{a}\ge\frac34.
\]
We have proved
\begin{equation}\label{eq:F-u-differentials}
 |dt_x(Z)|\le\frac{20\tau}{a},\qquad
 |dF_x(Z)|\ge\frac23|P_{L_x}Z|\ge\frac12
 \quad (|Z|=1).
\end{equation}
In particular, $dF_x$ is injective and hence is an isomorphism
between the two $n$-dimensional tangent spaces. The inverse
function theorem makes $F$ a local diffeomorphism.

To prove that $F$ is one-to-one, first note that its image is open
because it is a local diffeomorphism, and closed because $M$ is
compact. The Clifford hypersurface is connected, so $F$ is
surjective. Each fiber is a closed discrete subset of the compact
manifold $M$, hence is finite. Moreover, compactness makes this
local diffeomorphism a covering: for a given fiber, choose disjoint
local inverse neighborhoods of its finitely many points and shrink
their common image so that no other preimages occur. Such a
shrinking is possible because the complement of those neighborhoods
is compact and its image does not contain the chosen base point.

By \eqref{eq:u-C0}, the map $(F,t)=\Psi^{-1}\circ X$ takes
$M$ into
$\mathcal C_{p,q}(W_+,W_-)\times(-t_n^{\mathrm{tub}},
t_n^{\mathrm{tub}})$.
It is an embedding because $X$ is an embedding and $\Psi$ is a
diffeomorphism on this tube. Its image is connected, and the
invertibility of $dF$ says exactly that this image is transverse
to the interval fibers. All the hypotheses of
Lemma~\ref{lem:ordered-multisections} are now satisfied.
Hence the covering has degree one, and $F$ is a diffeomorphism.

Finally, define the height on the Clifford hypersurface by
$u=t\circ F^{-1}$. The identity $X=\Psi(F,t)$ becomes
\eqref{eq:radial-parametrization}, and \eqref{eq:u-C0} gives
$\|u\|_{C^0}\le8\tau$. The lower bound for $dF$ in
\eqref{eq:F-u-differentials} implies
$\|dF^{-1}\|_{\mathrm{op}}\le2$, where the source and target
norms are measured using $g_0$ and $g_M$, respectively.
For $z\in\mathcal C_{p,q}$ and $H\in T_z\mathcal C_{p,q}$,
the chain rule therefore gives
\[
 |du_z(H)|
 =|dt_{F^{-1}(z)}(d(F^{-1})_zH)|
 \le\frac{20\tau}{a}|d(F^{-1})_zH|_{g_M}
 \le\frac{40\tau}{a}|H|_{g_0}.
\]
Taking the supremum over $z$ and over $g_0$-unit vectors $H$
proves the derivative bound in \eqref{eq:radial-C1}.
\end{proof}
For the global radial parametrization $F$ from
Lemma~\ref{lem:global-radial}, write
\[
 g:=(F^{-1})^*g_M,\qquad
 \rho_g:=\frac{\dd\mu_g}{\dd\mu_0}.
\]
Throughout the following metric comparisons, the subscript $g_0$
denotes the \emph{uniform operator norm} relative to the Clifford metric.
For a symmetric covariant two-tensor $B$ and a symmetric
contravariant two-tensor $Q$ on $\mathcal C_{p,q}$, respectively, define
\begin{align*}
 \norm{B}_{g_0}
 &:=\sup_{z\in\mathcal C_{p,q}}
   \max_{\substack{v\in T_z\mathcal C_{p,q}\\g_0(v,v)=1}}
   |B_z(v,v)|,\\
 \norm{Q}_{g_0}
 &:=\sup_{z\in\mathcal C_{p,q}}
   \max_{\substack{\zeta\in T_z^*\mathcal C_{p,q}\\g_0^{-1}(\zeta,\zeta)=1}}
   |Q_z(\zeta,\zeta)|.
\end{align*}
In particular,
\[
 \norm{g-g_0}_{g_0}
 =\sup_{z\in\mathcal C_{p,q}}
   \max_{\substack{v\in T_z\mathcal C_{p,q}\\g_0(v,v)=1}}
   |g_z(v,v)-1|.
\]
These are operator norms rather than Hilbert--Schmidt norms.
Scalar inequalities such as those involving $|\rho_g-1|$ below
are understood pointwise, uniformly on $\mathcal C_{p,q}$.

\Needspace{10\baselineskip}
\begin{corollary}
\label{cor:radial-metric}
Under the hypotheses of Lemma~\ref{lem:global-radial}, suppose further that
\begin{equation}\label{eq:metric-smallness}
 \tau\le2^{-10}n^{-3/2}.
\end{equation}
Then
\begin{align}
 \norm{g-g_0}_{g_0}&\le\frac{64\tau}{a},
 \label{eq:metric-comparison}\\
 |\rho_g-1|&\le2^{13}n\tau^2,
 \label{eq:density-quadratic}\\
 \norm{\rho_g g^{-1}-g_0^{-1}}_{g_0}
 &\le\frac{256\tau}{a}+2^{13}n\tau^2.
 \label{eq:inverse-density-comparison}
\end{align}
In particular, the $L^2$ and $H^1$ norms defined by $g$ and $g_0$ are
comparable by a factor smaller than $2$.
\end{corollary}

\begin{proof}
Write $g_0=g_+\oplus g_-$, where $g_+$ and $g_-$ are the
induced round metrics on the factors $a\Sph(W_+)$ and $b\Sph(W_-)$,
respectively (pulled back to the product). The radial
parametrization gives the exact formula
\[
 g=c_+(u)^2g_++c_-(u)^2g_-+du\otimes du.
\]
Since $a\le b$, both $\alpha=b/a$ and $\beta=a/b$ are at most $1/a$.
Equations~\eqref{eq:radial-C1} and \eqref{eq:metric-smallness} give
\[
 |c_\pm(u)-1|\le\frac{12\tau}{a},\qquad
 |c_\pm(u)^2-1|\le\frac{36\tau}{a},\qquad
 |du|_{g_0}^2\le\frac{1600\tau^2}{a^2}.
\]
Since $a\ge n^{-1/2}$ and
$\tau/a\le2^{-10}n^{-1}$, the last term is smaller than
$28\tau/a$. This proves \eqref{eq:metric-comparison}.

To estimate the density, set
$g_u=c_+(u)^2g_++c_-(u)^2g_-$. The rank-one determinant formula gives
\begin{equation}\label{eq:exact-graph-density}
 \rho_g=c_+(u)^p c_-(u)^q\sqrt{1+|du|_{g_u}^2}.
\end{equation}
For $\ell(t)=p\log c_+(t)+q\log c_-(t)$, minimality of the
Clifford hypersurface gives
\begin{equation*}
 \ell(0)=0,\qquad \ell'(0)=-p\frac ba+q\frac ab=0.
\end{equation*}
On the interval between $0$ and $u$, both $c_\pm$ are at least $1/2$,
and direct differentiation yields
\[
 \ell''(t)=-\frac{p(1+\alpha^2)}{c_+(t)^2}
           -\frac{q(1+\beta^2)}{c_-(t)^2}.
\]
As $p(1+\alpha^2)=q(1+\beta^2)=n$, one has
$|\ell''(t)|\le8n$. Hence
\[
 |\ell(u)|\le4nu^2\le256n\tau^2.
\]
Also $g_u\ge\tfrac14g_0$, and therefore
\[
 0\le\frac12\log(1+|du|_{g_u}^2)
 \le\frac12|du|_{g_u}^2
 \le\frac{3200\tau^2}{a^2}\le3200n\tau^2.
\]
It follows from \eqref{eq:exact-graph-density} that
$|\log \rho_g|\le3456n\tau^2\le3456/(2^{20}n^2)<1/2$. Thus
\[
 |\rho_g-1|\le2|\log \rho_g|\le6912n\tau^2<2^{13}n\tau^2,
\]
which proves \eqref{eq:density-quadratic}.

Finally, \eqref{eq:metric-comparison} gives
$\norm{g^{-1}-g_0^{-1}}_{g_0}\le128\tau/a$, and $\rho_g\le2$.
Consequently,
\[
 \norm{\rho_g g^{-1}-g_0^{-1}}_{g_0}
 \le \rho_g\norm{g^{-1}-g_0^{-1}}_{g_0}+|\rho_g-1|
 \le\frac{256\tau}{a}+2^{13}n\tau^2.
\]
The norm comparison follows from these bounds and the smallness of
$64\tau/a$ and $2^{13}n\tau^2$.
\end{proof}

\subsection{A diameter bootstrap after radial identification}

Define
\begin{equation*}
 \Omega_{1,n}=4\sqrt{5+\Gamma_n}\,(n+1)+2\pi E_n,
 \qquad
 T_{1,n}^{\mathrm{spl}}=2\pi\sqrt{2\Omega_{1,n}^2+4E_n^2}.
\end{equation*}

\begin{proposition}
\label{prop:diameter-bootstrap}
Under the hypotheses of Theorem~\ref{thm:spectral-stability}, suppose
\begin{equation}\label{eq:bootstrap-initial-smallness}
 \tau_0:=T_{0,n}^{\mathrm{spl}}\sqrt\delta\le\frac1{80\sqrt n}.
\end{equation}
Then
\begin{equation}\label{eq:bootstrap-diameter}
 \diam(M)\le2\pi.
\end{equation}
For the same integers $p,q$ and the same positive and negative spectral
subbundles, the global eigenvalue estimate holds with
$\Omega_{1,n}\sqrt\delta$ in place of
$\Omega_{0,n}\sqrt\delta$. The fixed ambient splitting can be chosen
so that
\begin{equation}\label{eq:bootstrap-splitting}
 \sup_M\|\Pi_+-P_{W_+}\|_{\mathrm{op}}
 \le\tau_1:=T_{1,n}^{\mathrm{spl}}\sqrt\delta.
\end{equation}
\end{proposition}

\begin{proof}
Fix the base point $x_0$ used in the proof of
Lemma~\ref{lem:fixed-splitting}, and keep the resulting fixed subspaces
\[
 W_+=\mathcal W_+(x_0),\qquad W_-=\mathcal W_-(x_0).
\]
Their projection error is at most $\tau_0$.
Thus \eqref{eq:bootstrap-initial-smallness} allows us to apply
Lemma~\ref{lem:global-radial} to this splitting. We obtain a
diffeomorphism $F_0:M\to\mathcal C_{p,q}(W_+,W_-)$ satisfying
\[
 \|d(F_0^{-1})\|_{\mathrm{op}}\le2,
\]
where the norms are computed using $g_0$ on the Clifford hypersurface
and $g_M$ on $M$.

For any $x,y\in M$,
join the corresponding components of $F_0(x)$ and $F_0(y)$ by
constant-speed minimizing geodesics
\[
 \sigma_+:[0,1]\to a\Sph(W_+),\qquad
 \sigma_-:[0,1]\to b\Sph(W_-).
\]
Since the two round spheres have radii $a$ and $b$,
$|\dot\sigma_+|\le\pi a$ and $|\dot\sigma_-|\le\pi b$.
The curve $\sigma=\sigma_++\sigma_-$ lies in the Clifford
hypersurface and joins $F_0(x)$ to $F_0(y)$.
The factor subspaces are orthogonal, so
\[
 |\dot\sigma|_{g_0}^2
 =|\dot\sigma_+|^2+|\dot\sigma_-|^2
 \le\pi^2(a^2+b^2)=\pi^2.
\]
Pulling this curve back to $M$ gives
\begin{align*}
 \dist_M(x,y)
 &\le\operatorname{Length}_{g_M}(F_0^{-1}\circ\sigma)\\
 &=\int_0^1
   |d(F_0^{-1})_{\sigma(t)}\dot\sigma(t)|_{g_M}\,dt\\
 &\le2\int_0^1|\dot\sigma(t)|_{g_0}\,dt
 \le2\pi.
\end{align*}
Taking the supremum over $x,y$ proves \eqref{eq:bootstrap-diameter}.

For the spectral estimate, let $x_*$ be the selected
point in the proof of Theorem~\ref{thm:spectral-stability}.
For $x\ne x_*$, choose a unit-speed minimizing geodesic
$\gamma:[0,\ell]\to M$ from $x_*$ to $x$. The diameter bound
just proved gives $\ell\le2\pi$.
Write $\mathcal P_t:T_{x_*}M\to T_{\gamma(t)}M$ for parallel
transport along the initial segment of $\gamma$, and put
$\mathcal P_\gamma=\mathcal P_\ell$.
Differentiating in a parallel orthonormal frame and integrating yields
\[
 \mathcal P_\gamma^{-1}A(x)\mathcal P_\gamma-A(x_*)
 =\int_0^\ell
   \mathcal P_t^{-1}(\nabla_{\dot\gamma(t)}A)\mathcal P_t\,dt.
\]
Since parallel transport is an isometry and
$|\nabla A|\le E_n\sqrt\delta$ by
Proposition~\ref{prop:global-gradient}, it follows that
\begin{align*}
 \|A(x)-\mathcal P_\gamma A(x_*)\mathcal P_\gamma^{-1}\|_{\mathrm{op}}
 &\le\int_0^\ell|\nabla_{\dot\gamma(t)}A|\,dt\\
 &\le\ell E_n\sqrt\delta
 \le2\pi E_n\sqrt\delta.
\end{align*}

List the eigenvalues in increasing order as
$\kappa_1\le\cdots\le\kappa_n$.
Conjugation by $\mathcal P_\gamma$ preserves eigenvalues, so Weyl's
inequality gives
\[
 |\kappa_j(x)-\kappa_j(x_*)|
 \le2\pi E_n\sqrt\delta,\qquad 1\le j\le n.
\]
At $x_*$, the selected-point argument in
Theorem~\ref{thm:spectral-stability} bounds the negative and positive
cluster errors by $4\sqrt{5+\Gamma_n}\,(n+1)\sqrt\delta$.
With the choice of normal and the notation $\alpha,\beta$ fixed
at the beginning of this section, we therefore obtain
\[
 \begin{aligned}
 |\kappa_j(x)+\beta|
 &\le|\kappa_j(x_*)+\beta|+2\pi E_n\sqrt\delta\\
 &\le\Omega_{1,n}\sqrt\delta,\qquad 1\le j\le q,\\
 |\kappa_j(x)-\alpha|
 &\le|\kappa_j(x_*)-\alpha|+2\pi E_n\sqrt\delta\\
 &\le\Omega_{1,n}\sqrt\delta,\qquad q+1\le j\le n.
 \end{aligned}
\]
These estimates are also immediate at $x=x_*$.
Since $2\pi<4\sqrt{n+4}$, we have
$\Omega_{1,n}\le\Omega_{0,n}$.
The refined intervals are contained in the original positive and
negative intervals, and their separation satisfies
\[
 \alpha+\beta-2\Omega_{1,n}\sqrt\delta
 \ge\alpha+\beta-2\Omega_{0,n}\sqrt\delta\ge1.
\]
Thus the integers $p,q$ and the spectral subbundles $E_+,E_-$
are the same as before.

It remains to improve the fixed-projection estimate. Recall
\[
 U=aX-b\nu,\qquad V=bX+a\nu,\qquad
 \mathcal W_+=\operatorname{span}\{U\}\oplus E_+,\qquad
 \mathcal W_-=\operatorname{span}\{V\}\oplus E_-.
\]
These subspaces, and hence their orthogonal projections $\Pi_\pm$,
have not changed. Let $P_-$ denote the intrinsic projection onto $E_-$.
For a tangent vector $Z$ and a local section $Y$ of $E_+$, the
identities established in the proof of Lemma~\ref{lem:fixed-splitting}
and the refined spectral bounds give
\begin{align*}
 |P_-D_ZU|
 &=b|(A+\beta I)P_-Z|
 \le\Omega_{1,n}\sqrt\delta\,|Z|,\\
 |\langle D_ZY,V\rangle|
 &=a|\langle Z,(A-\alpha I)Y\rangle|
 \le\Omega_{1,n}\sqrt\delta\,|Z|\,|Y|.
\end{align*}
The intrinsic spectral-projection estimate in that proof uses only
the lower bound $1$ for the separation of the two clusters and
the bound for $|\nabla A|$. Both remain valid, so
\[
 |P_-\nabla_ZY|\le2E_n\sqrt\delta\,|Z|\,|Y|.
\]

At a fixed point, let
$B_Z=(D_Z\Pi_+)|_{\mathcal W_+}:\mathcal W_+\to\mathcal W_-$,
as in Lemma~\ref{lem:fixed-splitting}.
The same orthogonal decompositions give
\[
 B_ZU=P_-D_ZU,\qquad
 B_ZY=\langle D_ZY,V\rangle V+P_-\nabla_ZY.
\]
In the second formula the two summands are orthogonal. Consequently,
\[
 |B_ZU|\le\Omega_{1,n}\sqrt\delta\,|Z|,\qquad
 |B_ZY|\le\sqrt{\Omega_{1,n}^2+4E_n^2}\sqrt\delta\,|Z|\,|Y|.
\]
Every vector of $\mathcal W_+$ is uniquely $cU+Y$, with
$|cU+Y|^2=c^2+|Y|^2$. Cauchy--Schwarz therefore yields
\begin{align*}
 |B_Z(cU+Y)|
 &\le\sqrt\delta\,|Z|
   \left(\Omega_{1,n}|c|
         +\sqrt{\Omega_{1,n}^2+4E_n^2}\,|Y|\right)\\
 &\le\sqrt{2\Omega_{1,n}^2+4E_n^2}\sqrt\delta\,|Z|
        \sqrt{c^2+|Y|^2}.
\end{align*}
As proved in Lemma~\ref{lem:fixed-splitting}, differentiation of
$\Pi_+^2=\Pi_+$ and self-adjointness give
\[
 D_Z\Pi_+
 =\begin{pmatrix}0&B_Z^*\\B_Z&0\end{pmatrix}
 \quad\text{on }\mathcal W_+\oplus\mathcal W_-.
\]
Thus $\|D_Z\Pi_+\|_{\mathrm{op}}=\|B_Z\|_{\mathrm{op}}$, and
\[
 \|D_Z\Pi_+\|_{\mathrm{op}}
 \le\sqrt{2\Omega_{1,n}^2+4E_n^2}\sqrt\delta\,|Z|.
\]

For any $x\ne x_0$, let $\zeta:[0,\ell]\to M$ be a unit-speed
minimizing geodesic from the original base point $x_0$ to $x$.
Now $\ell\le2\pi$, and $P_{W_+}=\Pi_+(x_0)$.
All these ambient projections act on the same Euclidean space, so
\[
 \Pi_+(x)-P_{W_+}
 =\int_0^\ell D_{\dot\zeta(t)}\Pi_+\,dt.
\]
The derivative estimate gives
\begin{align*}
 \|\Pi_+(x)-P_{W_+}\|_{\mathrm{op}}
 &\le\ell\sqrt{2\Omega_{1,n}^2+4E_n^2}\sqrt\delta\\
 &\le2\pi\sqrt{2\Omega_{1,n}^2+4E_n^2}\sqrt\delta\\
 &=T_{1,n}^{\mathrm{spl}}\sqrt\delta=\tau_1.
\end{align*}
The estimate is trivial at $x=x_0$; taking the supremum proves
\eqref{eq:bootstrap-splitting}.
The complementary projection has the same error because
$\Pi_--P_{W_-}=-(\Pi_+-P_{W_+})$.

Finally, $\Omega_{1,n}\le\Omega_{0,n}$ and
$2\pi<4\sqrt{n+4}$ imply
$T_{1,n}^{\mathrm{spl}}\le T_{0,n}^{\mathrm{spl}}$, hence
$\tau_1\le\tau_0\le1/(80\sqrt n)$.
The fixed subspaces are still $\mathcal W_\pm(x_0)$, so the
radial map $F_0$, which is defined solely by these subspaces and
$a,b$, is unchanged.
Applying Lemma~\ref{lem:global-radial} with the improved projection
error $\tau_1$ gives, for the same radial height $u$,
\[
 \|u\|_{C^0}\le8\tau_1,\qquad
 \|du\|_{C^0(g_0)}\le\frac{40\tau_1}{a}.
\]
\end{proof}

\section{Rigidity from an ambient quadratic defect}\label{sec:rigidity}

Fix $1\le p\le q$, $p+q=n$, and put $a=\sqrt{p/n}$ and
$b=\sqrt{q/n}$. Throughout this section, $M$ is minimal and satisfies
the geometric hypotheses of Lemma~\ref{lem:global-radial}:
the moving projection $\Pi_+$ satisfies
\eqref{eq:adapted-projection}, and a fixed projection $P_0=P_{W_+}$
satisfies \eqref{eq:radial-projection-assumption}. No curvature
pinching is assumed in this section. Let $F:M\to\mathcal C_{p,q}$ be
the radial diffeomorphism, and write
\[
 \widetilde X:=X\circ F^{-1},\qquad g=(F^{-1})^*g_M.
\]
The reference metric is $g_0$, and $J=\Delta_{g_0}+2n$ is the Jacobi
operator of the Clifford hypersurface, not of $M$.

The argument has three parts. We first record the inverse estimate for
$J$ away from its rotational kernel. We then choose a nearby ambient
projection $P$ so that $\vartheta=(|PX|^2-a^2)\circ F^{-1}$ is
orthogonal to that kernel, keeping $F$, $g$, and $g_0$ fixed.
Finally, an exact equation for $|PX|^2-a^2$ and a weighted estimate
for its quadratic error give
\[
 \|J\vartheta\|_{H_n^{-1}}
 \le640\sqrt n\,\tau\|\vartheta\|_{H_n^1}.
\]
The spectral estimate then proves rigidity for
$\tau\le2^{-10}n^{-3/2}$. Only first derivatives of the radial
parametrization enter this comparison.

\subsection{The reference operator and its inverse}

Choose orthonormal bases $(e_i)_{i=1}^{p+1}$ in $W_+$ and
$(f_j)_{j=1}^{q+1}$ in $W_-$. At
$z=a\xi+b\eta\in\mathcal C_{p,q}$, set
$\xi_i=\langle\xi,e_i\rangle$ and
$\eta_j=\langle\eta,f_j\rangle$.
All norms in this subsection are computed with $g_0$. We equip $H_n^1:=H^1(\mathcal C_{p,q};\R)$
and its dual $H_n^{-1}$ with
\[
 \|w\|_{H_n^1}^2=n\|w\|_2^2+\|dw\|_2^2,\qquad
 \|\Lambda\|_{H_n^{-1}}
 =\sup_{\varphi\ne0}
 \frac{|\langle\Lambda,\varphi\rangle|}{\|\varphi\|_{H_n^1}},
\]
where $\|\cdot\|_2$ is the $L^2(d\mu_0)$ norm.
The brackets $\langle\Lambda,\varphi\rangle$ denote the duality
pairing between $H_n^{-1}$ and $H_n^1$; for one-forms we set
$\langle\alpha,\beta\rangle_{g_0}:=g_0^{-1}(\alpha,\beta)$.
The weak action of $J$ is
\[
 \langle Jw,\varphi\rangle
 =-\int\langle dw,d\varphi\rangle_{g_0}\dd\mu_0
    +2n\int w\varphi\dd\mu_0.
\]
Since $|A_{\mathrm{Cl}}|^2=n$, this is the Clifford Jacobi operator.
Products of spherical harmonics have negative-Laplacian eigenvalues
\[
 \sigma_{\ell,m}
 =n\left(\frac{\ell(\ell+p-1)}p+
          \frac{m(m+q-1)}q\right),\qquad \ell,m\ge0.
\]
The only eigenvalues below $2n$ are $0,n$; the eigenspace at $2n$ is
\[
 K:=\ker J
 =\operatorname{span}\{\phi_{ij}=\xi_i\eta_j:
       1\le i\le p+1,\ 1\le j\le q+1\}.
\]
These functions are the normal components, up to sign, of rotations
mixing the two factors. They are mutually orthogonal, and
\begin{equation}\label{eq:phi-L2}
 \int\phi_{ij}^2\dd\mu_0
 =\frac{\Vol(\mathcal C_{p,q})}{(p+1)(q+1)}.
\end{equation}

\begin{lemma}\label{lem:Jacobi-inverse}
For $w\in H_n^1$ with $w\perp K$ in $L^2(d\mu_0)$,
\begin{equation}\label{eq:H1-Hminus1-Jacobi}
 \|w\|_{H_n^1}
 \le\frac{3q+2}{2}\|Jw\|_{H_n^{-1}}
 \le\frac{3n-1}{2}\|Jw\|_{H_n^{-1}}.
\end{equation}
The first constant is optimal for these norms.
\end{lemma}

\begin{proof}
The smallest eigenvalue above $2n$ is $2n+2n/q$, so
\[
 \sup_{\sigma\in\spec(-\Delta_{g_0}),\ \sigma\ne2n}
 \frac{n+\sigma}{|2n-\sigma|}
 =\max\left\{\frac12,2,\frac{3q+2}{2}\right\}
 =\frac{3q+2}{2}.
\]
Indeed, for $\sigma>2n$ the ratio is $1+3n/(\sigma-2n)$ and
is decreasing. If $w=\sum_jc_j\psi_j$ in an $L^2$-orthonormal
Laplacian eigenbasis, the definitions and integration by parts give
\[
 \|w\|_{H_n^1}^2=\sum_j(n+\sigma_j)c_j^2,\qquad
 \|Jw\|_{H_n^{-1}}^2
 =\sum_j\frac{(2n-\sigma_j)^2}{n+\sigma_j}c_j^2.
\]
The second formula follows by weighted Cauchy--Schwarz and finite
spectral test sums. The coefficients with $\sigma_j=2n$ vanish by
orthogonality, proving the estimate. A nonzero harmonic of bidegree
$(0,2)$ attains the first constant.
\end{proof}

\subsection{Balancing by graph coordinates}

Nearby subspaces can be parametrized as linear graphs. This avoids
differentiating matrix exponentials and separates the linear mixed
block from the quadratic diagonal blocks.

\begin{lemma}\label{lem:balanced-projection}
If $\tau\le1/(128n)$, there is an ambient orthogonal projection
$\bar P$ of rank $p+1$ such that
\begin{equation}\label{eq:balanced-orthogonality}
 \vartheta=(|\bar PX|^2-a^2)\circ F^{-1}\perp K
 \quad\text{in }L^2(d\mu_0),
\end{equation}
and
\begin{equation}\label{eq:balanced-projection-distance}
 \sup_M\|\Pi_+-\bar P\|_{\mathrm{op}}
 \le32\sqrt{pq}\,\tau.
\end{equation}
The radial map $F$ and the metrics $g,g_0$ are unchanged.
\end{lemma}

\begin{proof}
Set $d_K=(p+1)(q+1)=\dim K$, and use $|B|$ for the Hilbert--Schmidt norm
of a $(p+1)\times(q+1)$ matrix. Define the moment map
\[
 \mathcal M(v)
 :=\frac{d_K}{2ab}\fint_{\mathcal C_{p,q}}v\,\xi\eta^T\dd\mu_0,
 \qquad
 \|v\|_{2,\mathrm{av}}^2:=\fint v^2\dd\mu_0.
\]
Here $\fint$ denotes the integral divided by
$\Vol(\mathcal C_{p,q})$. Orthogonality in \eqref{eq:phi-L2}
and Bessel's inequality give
\begin{equation}\label{eq:coefficient-map-bound}
 |\mathcal M(v)|\le\frac{\sqrt{d_K}}{2ab}\|v\|_{2,\mathrm{av}},
 \qquad \mathcal M(2ab\,\xi^TB\eta)=B,
 \qquad \|\xi^TB\eta\|_{2,\mathrm{av}}=\frac{|B|}{\sqrt{d_K}}.
\end{equation}
Write $\widetilde X=r\xi+s\eta$, using the original radial parametrization.
Thus $r=a\cos u-b\sin u$, $s=b\cos u+a\sin u$, and $|u|\le8\tau$.
Set $f_0=r^2-a^2$ and $\mathbf m_0=\mathcal M(f_0)$. Since $ab\ge1/n$ and
$\tau\le ab/32$,
\begin{equation}\label{eq:vartheta0-bound}
 |f_0|\le16ab\tau+64\tau^2\le18ab\tau,
 \qquad |\mathbf m_0|\le9\sqrt{d_K}\,\tau.
\end{equation}
Also $|(rs)'(u)|\le1$, because $r'=-s$, $s'=r$, and
$r^2+s^2=1$. Consequently the linear map
\[
 \mathcal L(B):=\mathcal M(2rs\,\xi^TB\eta)
\]
satisfies
\begin{equation}\label{eq:mixed-moment-bound}
 \|\mathcal L-I\|\le\epsilon_{\mathrm{bal}}:=\frac{8\tau}{ab}\le\frac1{16}.
\end{equation}
The operator norm here and below is induced by the Hilbert--Schmidt
norm on matrices. Indeed, $|rs-ab|\le|u|\le8\tau$, and
\eqref{eq:coefficient-map-bound} gives
\[
 |\mathcal M(2(rs-ab)\,\xi^TB\eta)|
 \le\frac{\|rs-ab\|_\infty}{ab}|B|
 \le\frac{8\tau}{ab}|B|.
\]
Thus no additional factor depending on $d_K$ occurs.

For a matrix $B:W_-\to W_+$, let $P_B$ be the orthogonal projection
onto the graph $\{v+B^Tv:v\in W_+\}$. Its block formula is
\[
 P_B=\begin{pmatrix}I\\B^T\end{pmatrix}
       (I+BB^T)^{-1}\begin{pmatrix}I&B\end{pmatrix}
 =P_0+\begin{pmatrix}D_+(B)&Z(B)\\Z(B)^T&D_-(B)\end{pmatrix},
\]
where
\[
 \begin{split}
 Z(B)&=(I+BB^T)^{-1}B,\\
 D_+(B)&=(I+BB^T)^{-1}-I,\\
 D_-(B)&=I-(I+B^TB)^{-1}.
 \end{split}
\]
For $|B_1|,|B_2|\le R$, elementary differentiation of the inverse
matrix gives
\begin{align}
 \|D_\pm(B_1)-D_\pm(B_2)\|_{\mathrm{op}}
 &\le2R|B_1-B_2|,\label{eq:graph-diagonal-bound}\\
 |(Z(B_1)-B_1)-(Z(B_2)-B_2)|
 &\le3R^2|B_1-B_2|.\label{eq:graph-mixed-bound}
\end{align}
For clarity, the derivative of $(I+BB^T)^{-1}$ in direction $C$ is
\[
 -(I+BB^T)^{-1}(CB^T+BC^T)(I+BB^T)^{-1}.
\]
Its operator and Hilbert--Schmidt norms are at most $2R|C|$.
Together with $Z(B)-B=D_+(B)B$ and
$\|D_+(B)\|_{\mathrm{op}}\le R^2$, this proves the second bound;
the formula with $B^TB$ proves the first bound for $D_-$.
Moreover, the singular values of $B$ give
\begin{equation}\label{eq:graph-projection-distance}
 \|P_B-P_0\|_{\mathrm{op}}
 =\frac{\|B\|_{\mathrm{op}}}{\sqrt{1+\|B\|_{\mathrm{op}}^2}}
 \le |B|.
\end{equation}

The equation $\mathcal M(|P_B\widetilde X|^2-a^2)=0$ is precisely the required
orthogonality. Its useful form is
\begin{equation}\label{eq:moment-map}
 \mathbf m_0+\mathcal L(Z(B))+\mathcal N(B)=0,
\end{equation}
where
\[
 \mathcal N(B)=\mathcal M\bigl(f_0\{
       \xi^TD_+(B)\xi-\eta^TD_-(B)\eta\}\bigr).
\]
Indeed, since $P_B$ is an orthogonal projection, its block
formula yields
\[
 |P_B\widetilde X|^2-a^2=f_0+r^2\xi^TD_+(B)\xi
       +2rs\xi^TZ(B)\eta+s^2\eta^TD_-(B)\eta.
\]
Use $r^2=a^2+f_0$ and $s^2=b^2-f_0$. The moments of
$a^2\xi^TD_+(B)\xi$ and $b^2\eta^TD_-(B)\eta$ vanish by
reflection symmetry in the other factor. By
\eqref{eq:coefficient-map-bound}, \eqref{eq:vartheta0-bound}, and
\eqref{eq:graph-diagonal-bound},
\[
 |\mathcal N(B_1)-\mathcal N(B_2)|
 \le36\sqrt{d_K}\,\tau R|B_1-B_2|.
\]

Take $R=12\sqrt{d_K}\,\tau\le3/32$, and rewrite
\eqref{eq:moment-map} as the fixed-point equation $B=\mathcal T(B)$,
where
\[
 \mathcal T(B)=-\mathbf m_0-(\mathcal L-I)B
               -\mathcal L(Z(B)-B)-\mathcal N(B).
\]
On $|B|\le R$, its Lipschitz constant is at most
\[
 \epsilon_{\mathrm{bal}}+3(1+\epsilon_{\mathrm{bal}})R^2+36\sqrt{d_K}\,\tau R
 =\epsilon_{\mathrm{bal}}+(6+3\epsilon_{\mathrm{bal}})R^2
 \le\frac1{16}+\frac{99}{16}\left(\frac3{32}\right)^2<\frac14.
\]
Since $\mathcal T(0)=-\mathbf m_0$, it maps this ball into itself:
$|\mathcal T(B)|\le9\sqrt{d_K}\,\tau+R/4=R$.
The contraction theorem gives a solution $B_*$, and we take
$\bar P=P_{B_*}$. If $\tau=0$, simply take $B_*=0$.
Finally, \eqref{eq:graph-projection-distance} and
$\sqrt{(p+1)(q+1)}\le2\sqrt{pq}$ give
\[
 \sup_M\|\Pi_+-\bar P\|_{\mathrm{op}}
 \le\tau+12\sqrt{d_K}\,\tau
 \le25\sqrt{pq}\,\tau\le32\sqrt{pq}\,\tau.
\]
\end{proof}

\subsection{The weighted defect and rigidity}

The following estimate retains the different weights of the two
normal-tilt components. These weights remove the extra factor
$a^{-1}$ that would result from bounding both components by their
unweighted sum.

\begin{lemma}\label{lem:quadratic-tilt-bound}
For a fixed orthogonal projection $P$ of rank $p+1$, set
\[
 f_P=|PX|^2-a^2,\qquad
 \mathcal E_P=|PX|^2+|P\nu|^2-1.
\]
Minimality gives the exact equation
\begin{equation}\label{eq:exact-defect-PDE}
 (\Delta_M+2n)f_P=-2\mathcal E_P.
\end{equation}
Here $\nabla f_P$ and $|\nabla f_P|$ are computed with respect
to the induced metric $g_M$. If
$\sup_M\|\Pi_+-P\|_{\mathrm{op}}\le\varepsilon\le a/8$, then
\begin{equation}\label{eq:weighted-tilt-estimate}
 |\mathcal E_P|\le\frac{\varepsilon}{ab}|\nabla f_P|.
\end{equation}
\end{lemma}

\begin{proof}
The minimal immersion identities and the ambient trace decomposition give
\[
 \Delta_MX=-nX,\qquad
 \Delta_M|PX|^2=2\tr(P|_{TM})-2n|PX|^2,
\]
\[
 p+1=|PX|^2+|P\nu|^2+\tr(P|_{TM}).
\]
Substituting and using $na^2=p$ proves \eqref{eq:exact-defect-PDE}.
For the estimate, put $Q=I-P$, $r=|PX|$, and $s=|QX|$.
Because $\Pi_+X=aU$ and $(I-\Pi_+)X=bV$, the projection bound gives
\[
 |r-a|\le\varepsilon,\quad |s-b|\le\varepsilon,\qquad
 \frac{7a}{8}\le r\le\frac{9a}{8},\quad
 \frac{7b}{8}\le s\le\frac{9b}{8}.
\]
Write $\xi=PX/r$, $\eta=QX/s$, $N=-s\xi+r\eta$, and
\[
 L_+=\operatorname{im}P\cap\xi^\perp,\qquad
 L_-=\operatorname{im}Q\cap\eta^\perp.
\]
Let $P_{L_+}$ and $P_{L_-}$ denote the orthogonal projections
onto these subspaces.
Here $X^\perp:=\{Y\in\R^{n+2}:\langle Y,X\rangle=0\}
=T_X\Sph^{n+1}(1)$ is the Euclidean orthogonal complement of the
position vector $X$. The spherical unit normal $\nu\in X^\perp$
therefore has the orthogonal decomposition
\begin{equation}\label{eq:normal-tilt-decomposition}
 \nu=cN+w_++w_-,\qquad w_\pm\in L_\pm.
\end{equation}
Using $c^2+|w_+|^2+|w_-|^2=1$, direct substitution gives
\begin{equation}\label{eq:exact-defect-algebra}
 \mathcal E_P=r^2|w_+|^2-s^2|w_-|^2,
 \qquad |\nabla f_P|=2rs|w|,\quad w=w_++w_-.
\end{equation}
For the gradient identity, project the spherical gradient $-2rsN$
onto $TM$.

Now $|PV|\le\varepsilon$ and $|QU|\le\varepsilon$, by
$\Pi_+V=0$ and $\Pi_+U=U$. Projecting
$V=bX+a\nu$ onto $L_+$ and $U=aX-b\nu$ onto $L_-$ gives
\[
 a w_+=P_{L_+}PV,\qquad -b w_-=P_{L_-}QU.
\]
Thus $|w_+|\le\varepsilon/a$ and $|w_-|\le\varepsilon/b$.
Keeping the weights in \eqref{eq:exact-defect-algebra}, we obtain
\[
 \begin{split}
 |\mathcal E_P|
 &\le\varepsilon\left(\frac{r^2}{a}|w_+|
                      +\frac{s^2}{b}|w_-|\right)\\
 &\le\varepsilon\sqrt{\frac{r^4}{a^2}+\frac{s^4}{b^2}}\,|w|
 \le\frac{81}{64}\varepsilon|w|,
 \qquad
 |\nabla f_P|\ge\frac{49}{32}ab|w|.
 \end{split}
\]
Since $81/98<1$, these estimates prove
\eqref{eq:weighted-tilt-estimate}, including the case $w=0$.
\end{proof}

\begin{theorem} 
\label{thm:quantitative-rigidity}
Under the geometric hypotheses of Lemma~\ref{lem:global-radial},
suppose that $M$ is minimal and
\begin{equation}\label{eq:qd-rigidity-smallness}
 \tau\le2^{-10}n^{-3/2}.
\end{equation}
Then $M$ is congruent to $\mathcal C_{p,q}$ by an ambient rotation.
\end{theorem}

\begin{proof}
Lemma~\ref{lem:global-radial} supplies $F$, and
Lemma~\ref{lem:balanced-projection} supplies $\bar P$ with
$\vartheta=f_{\bar P}\circ F^{-1}\perp K$. Put
$\varepsilon=32\sqrt{pq}\,\tau$. The smallness assumption gives
\[
 \frac{\varepsilon}{a}=32\sqrt{nq}\,\tau
 \le\frac{\sqrt q}{32n}<\frac18.
\]
Lemma~\ref{lem:quadratic-tilt-bound} therefore yields
\begin{equation}\label{eq:quadratic-tilt-estimate}
 |\mathcal E_{\bar P}|\le32n\tau|\nabla f_{\bar P}|,
\end{equation}
where we used $ab=\sqrt{pq}/n$.

We compare the two weak forms on the same reference Clifford
hypersurface. Pulling \eqref{eq:exact-defect-PDE} back by $F$ gives,
for every $\varphi\in H_n^1$,
\begin{equation}\label{eq:weak-defect-g}
 -\int\langle d\vartheta,d\varphi\rangle_g\dd\mu_g
 +2n\int\vartheta\varphi\dd\mu_g
 =-2\int(\mathcal E_{\bar P}\circ F^{-1})\varphi\dd\mu_g.
\end{equation}
Equivalently, with $\rho_g=\frac{\dd\mu_g}{\dd\mu_0}$, the precise
comparison identity is
\begin{align*}
 \langle J\vartheta,\varphi\rangle
 &=-2\int(\mathcal E_{\bar P}\circ F^{-1})
       \varphi\rho_g\dd\mu_0\\
 &\quad+\int(\rho_g g^{-1}-g_0^{-1})
       (d\vartheta,d\varphi)\dd\mu_0
       +2n\int(1-\rho_g)\vartheta\varphi\dd\mu_0.
\end{align*}
All integrals in this identity are over the reference
$\mathcal C_{p,q}$. By Corollary~\ref{cor:radial-metric},
the last two terms are bounded in absolute value by
\begin{equation}\label{eq:metric-form-error}
 \left(\frac{256\tau}{a}+3\cdot2^{13}n\tau^2\right)
       \|\vartheta\|_{H_n^1}\|\varphi\|_{H_n^1}
 \le\frac{512\tau}{a}
       \|\vartheta\|_{H_n^1}\|\varphi\|_{H_n^1}.
\end{equation}
Here the density term in the zeroth-order part is estimated using
$\|w\|_2\le n^{-1/2}\|w\|_{H_n^1}$. The last inequality follows
from \eqref{eq:qd-rigidity-smallness}. The same corollary gives
$\rho_g\le2$ and $\rho_g g^{-1}\le2g_0^{-1}$,
where the second inequality is in the quadratic-form sense on
$T^*\mathcal C_{p,q}$, since
\[
 \frac{256\tau}{a}+2^{13}n\tau^2
 \le\frac1{4n}+\frac1{128n^2}<1.
\]
Consequently, \eqref{eq:quadratic-tilt-estimate} and
Cauchy--Schwarz give
\begin{align*}
 2\left|\int(\mathcal E_{\bar P}\circ F^{-1})\varphi\dd\mu_g\right|
 &\le64n\tau\left(\int|d\vartheta|_g^2\dd\mu_g\right)^{1/2}
                \left(\int\varphi^2\dd\mu_g\right)^{1/2}\\
 &\le128\sqrt n\,\tau
       \|\vartheta\|_{H_n^1}\|\varphi\|_{H_n^1}.
\end{align*}
Combining this with \eqref{eq:metric-form-error} and
$a\ge n^{-1/2}$ proves
\begin{equation}\label{eq:weak-defect-estimate}
 \|J\vartheta\|_{H_n^{-1}}
 \le640\sqrt n\,\tau\|\vartheta\|_{H_n^1}.
\end{equation}
No derivative of $g-g_0$ is needed.

Finally, Lemma~\ref{lem:Jacobi-inverse} and
\eqref{eq:qd-rigidity-smallness} imply
\[
 \|\vartheta\|_{H_n^1}
 \le\frac{3q+2}{2}\,640\sqrt n\,\tau\|\vartheta\|_{H_n^1}
 \le\frac{15}{16}\|\vartheta\|_{H_n^1}.
\]
Thus $\vartheta=0$, and $|\bar PX|^2=a^2$ on $M$.
The regular level set
$\{x\in\Sph^{n+1}:|\bar Px|^2=a^2\}$ is the Clifford
hypersurface of the splitting
$\operatorname{im}\bar P\oplus\ker\bar P$. The embedded image
$X(M)$ is open in this connected level set by equality of dimensions,
and closed by compactness. Hence it is the entire level set.
\end{proof}

\section{The main theorem and the explicit constant}\label{sec:main-proof}

Define
\begin{equation}\label{eq:delta-hat}
 \widehat\delta_n
 :=\min\left\{
 \delta_n^{\mathrm{sp}},\quad
 \frac1{6400n(T_{0,n}^{\mathrm{spl}})^2},\quad
 \frac{2^{-20}}{n^3(T_{1,n}^{\mathrm{spl}})^2}
 \right\}.
\end{equation}
The second and third entries ensure the initial radial identification
and the refined local rigidity estimate, respectively. The power $n^{-3}$
in the third entry is the square of the local rigidity radius
$2^{-10}n^{-3/2}$; combined with
$(T_{1,n}^{\mathrm{spl}})^2=O(n^5)$, it gives an $n^{-8}$ gap.

\begin{lemma}\label{lem:direct-bound}
For every $n\ge3$,
\begin{equation}\label{eq:direct-bound}
 \widehat\delta_n\ge2^{-40}n^{-8}.
\end{equation}
\end{lemma}

\begin{proof}
The bound $\Gamma_n<3$ and \eqref{eq:E2-polynomial} give
\[
 4\sqrt{5+\Gamma_n}\,(n+1)\le16n,
 \qquad E_n^2\le192n^5.
\]
Using $(x+y)^2\le2x^2+2y^2$ gives
\begin{align*}
 2\Omega_{0,n}^2+4E_n^2
 &\le64(5+\Gamma_n)(n+1)^2+\bigl(64(n+4)+4\bigr)E_n^2\\
 &\le1024n^2+29184n^6<2^{15}n^6.
\end{align*}
For the refined estimate, $(x+y)^2\le3x^2+\tfrac32y^2$ gives
\begin{align*}
 2\Omega_{1,n}^2+4E_n^2
 &\le96(5+\Gamma_n)(n+1)^2+(12\pi^2+4)E_n^2\\
 &<1536n^2+23808n^5<24000n^5.
\end{align*}
Here $64(n+4)+4\le152n$, $\pi^2<10$,
$1024/n^4<13$, and $1536/n^3<57$ for $n\ge3$.
Consequently,
\begin{equation}\label{eq:T-both-upper}
 (T_{0,n}^{\mathrm{spl}})^2<2^{21}n^7,
 \qquad
 (T_{1,n}^{\mathrm{spl}})^2<960000n^5<2^{20}n^5.
\end{equation}

The entries in the spectral threshold satisfy
\begin{align*}
 \frac n{64}&\ge\frac3{64}>2^{-5},
 &\frac{n}{2L_n^{\mathrm{sel}}}&\ge2^{-5},\\
 \frac1{64(5+\Gamma_n)(n^2-1)^2}&\ge2^{-9}n^{-4},
 &\frac1{4(n-1)\Omega_{0,n}^2}&\ge2^{-16}n^{-7}.
\end{align*}
Here we used $5+\Gamma_n<8$, $L_n^{\mathrm{sel}}<8(n+1)$,
and $(n^2-1)^2<n^4$; the last inequality follows from the bound
$\Omega_{0,n}^2<2^{14}n^6$ proved above.
All these quantities, and $1/8$, exceed $2^{-40}n^{-8}$.
Moreover, since $6400<2^{13}$,
\[
 \frac1{6400n(T_{0,n}^{\mathrm{spl}})^2}
 >2^{-34}n^{-8}>2^{-40}n^{-8}.
\]
Finally, \eqref{eq:T-both-upper} gives
\[
 \frac{2^{-20}}{n^3(T_{1,n}^{\mathrm{spl}})^2}
 >\frac{2^{-20}n^{-3}}{2^{20}n^5}
 =2^{-40}n^{-8}.
\]
This proves \eqref{eq:direct-bound}.
\end{proof}

\begin{proof}[\textbf{Proof of Theorem~\ref{thm:main-intro}}]
We prove the stronger gap
\begin{equation}\label{eq:hat-gap}
 S_{\max}>n+\widehat\delta_n.
\end{equation}
Suppose instead that $S_{\max}\le n+\widehat\delta_n$ for a hypersurface
satisfying the hypotheses of the theorem. Since
$0<\widehat\delta_n\le\delta_n^{\mathrm{sp}}$, Theorem~\ref{thm:spectral-stability}
applies with $\delta=\widehat\delta_n$. The second entry in
\eqref{eq:delta-hat} gives
\[
 T_{0,n}^{\mathrm{spl}}\sqrt{\widehat\delta_n}
 \le\frac1{80\sqrt n}.
\]
Proposition~\ref{prop:diameter-bootstrap} therefore gives
$\diam(M)\le2\pi$ and the refined ambient projection bound with
\[
 \tau=T_{1,n}^{\mathrm{spl}}\sqrt{\widehat\delta_n}
 \le2^{-10}n^{-3/2},
\]
where the last inequality is the third entry in \eqref{eq:delta-hat}.
Theorem~\ref{thm:quantitative-rigidity} forces $M$ to be Clifford,
contrary to the hypotheses. This proves \eqref{eq:hat-gap}, and
Lemma~\ref{lem:direct-bound} yields \eqref{eq:main-intro}.
\end{proof}


\medskip
\noindent\textbf{Acknowledgements.}
The authors would like to thank Professors Jianquan Ge, Wenjiao Yan and Yalong Shi for their help and support.
\par\bigskip
\noindent\textbf{Declaration of generative AI use.}
The mathematical ideas and proof strategies were developed by the authors. OpenAI's ChatGPT (GPT-6) was used to assist in reviewing draft proofs and improving the organization and language of the manuscript. The authors critically evaluated the AI-generated suggestions and take full responsibility for all mathematical statements, proofs, calculations, references, and the final manuscript.

\par\bigskip
\noindent\textbf{Data Availability Materials.}
Data sharing is not applicable to this paper as no new data were created or analyzed in this study.

\par\bigskip
\noindent\textbf{Conflict of Interest.}
The authors state that there is no conflict of interest.

\end{document}